\documentclass[11pt]{article}
\usepackage[numbers,sort&compress]{natbib}
\usepackage{enumerate}
\usepackage{amscd}
\usepackage{amsmath}
\usepackage{latexsym}
\usepackage{amsfonts}
\usepackage{setspace}
\usepackage{amssymb}
\usepackage{amsthm}
\usepackage{verbatim}
\usepackage{mathrsfs}
\usepackage{enumerate}
\usepackage[hypertexnames=false]{hyperref}
\usepackage[utf8]{inputenc}
\usepackage{amsmath, amssymb, pgfplots}
\pgfplotsset{compat = newest, width = 12cm, height =12cm}
\usepackage{tikz}
\usepackage{caption}

\theoremstyle{plain}\newtheorem{definition}{Definition}[section]
\theoremstyle{plain}\newtheorem{theorem}{Theorem}[section]
\theoremstyle{plain}\newtheorem{lemma}[theorem]{Lemma}
\theoremstyle{plain}\newtheorem{coro}[theorem]{Corollary}
\theoremstyle{plain}
\theoremstyle{definition}
\theoremstyle{definition}\newtheorem{remark}{Remark}[section]
\usepackage{xcolor}

\allowdisplaybreaks

\numberwithin{equation}{section}
\begin{document}
	\title{Global Strong Solutions to the Cauchy Problem of One-Dimensional Isentropic Compressible Navier–Stokes Equations with Far-Field Vacuum}
	\author{Quansen Jiu\footnote{School of Mathematical Sciences, Capital Normal University, Beijing, 100048, P. R. China. Email: jiuqs@cnu.edu.cn}~~~\,\,\,\,Qinyu Zhang\footnote{School of Mathematical Sciences, Capital Normal University, Beijing, 100048, P. R. China. Email: 2250501014@cnu.edu.cn}}
	\date{}
	\maketitle
	\begin{abstract}
		This paper is concerned with the Cauchy problem
		for the one-dimensional isentropic compressible Navier--Stokes equations with density-dependent viscosity
		$\mu(\varrho)=1+\varrho^\beta (\beta \geq 0)$
		and far-field vacuum. We first prove the global
		existence and uniqueness of strong solutions without imposing any spatial
		weights, which extends the result of Liang--Lu
		[Bound. Value Probl. 2015, Article No. 100 (2015)], obtained under weighted assumptions on the initial data. Interior vacuum is allowed in our result. Secondly, we prove that, for slowly decaying initial densities, the velocity  $v$ belongs to $L^2(0,T;L^2(\mathbb{R}))$, if the initial velocity belongs to $L^2(\mathbb{R})$, while for fast decaying initial densities, the $L^2$-integrability of the velocity is lost instantaneously. As a result, for the one-dimensional isentropic compressible Navier--Stokes equations, our results extend ones of Li--Wang--Xin [Arch. Ration. Mech. Anal.
		232(2):557--590, 2019] in which the compact support of the initial density is required and provide a rigorous proof  of the breakdown phenomenon induced by fast decay of the initial data, which was  studied by Rozanova [J. Differential Equations 245(7):1762--1774, 2008]. The far-field decay rates of the initial density obtained in our results are sharp and our proof is based on Lagrangian coordinates, which can be transformed back to Eulerian ones via the flow map.
	\end{abstract}
	\section{Introduction and main results}
	\indent In this paper, we consider the following  isentropic compressible Navier–Stokes equations:
	\begin{align}\label{eq1}
		\begin{cases}
			&\rho_t + (\rho u)_x = 0,\\
			&\rho(u_t + u u_x) + p_x - (\mu(\rho) u_x)_x = 0,
		\end{cases}
	\end{align}
	where $x \in \mathbb{R}$, $t>0$, $\rho=\rho(x,t)$ and $u=u(x,t)$ represent the density and the velocity of the fluid, respectively. The pressure is given by $p = p(\rho) = A \rho^{\gamma}$ with adiabatic exponent $\gamma > 1$. Assume that $\mu(\rho)=1 + b \rho^{\beta}$ with $\beta \geq 0$. Without loss of generality, we take $A=b=1$.\\
	\indent The initial data are imposed as
	\begin{align}\label{initial euler}
		\rho(x,0)=\rho_0(x),\quad u(x,0)=u_0(x),\quad x\in \mathbb{R},
	\end{align}
	and the far-field behavior  is prescribed as
	\begin{align}
		\rho \to 0, \ {\rm as}\  \  |x| \to \infty.
	\end{align}
	
	When the viscosity is a constant, the well-posedness of the compressible Navier-Stokes equations has been extensively studied. In the absence of vacuum, the local existence and uniqueness of classical solution was proved by Nash \cite{Nash1962} and Serrin \cite{Serrin1959}. One of the earliest results on global well-posedness was established by Kanel' \cite{Kanel1968}, who  proved the global existence and uniqueness of classical solutions to the Cauchy problem for the one-dimensional isentropic compressible Navier–Stokes equations with arbitrarily large, sufficiently smooth initial data. For the non-isentropic case, see \cite{KazhikhovShelukhin1977}. The global well-posedness of weak solutions to the one-dimensional isentropic compressible Navier-Stokes equations was proved by Serre \cite{Seere1986}.  Hoff \cite{Hoff1986,Hoff1987} further established the global existence of weak solutions for large, non-smooth initial data, allowing jump discontinuities in the initial density. Moreover, Hoff and Smoller \cite{HoffSmoller2001} showed that, for the one-dimensional compressible Navier–Stokes equations, if no vacuum is present initially, then no vacuum will form at any later finite time. For the multidimensional case, the pioneering global well-posedness theory for small perturbations of a non-vacuum equilibrium state was established by Matsumura and Nishida \cite{MatsumuraNishida1980} and later developed by many mathematicians, see, \cite{ChenMiaoZhang2010,Danchin2000,Haspot2011} for instance. In the presence of vacuum, the major breakthrough for large data was achieved by Lions \cite{Lions1998}, who proved the global existence of finite-energy weak solutions in 3D for the adiabatic exponent $\gamma \geq \frac{9}{5}$. This restriction was later weakened to $\gamma > \frac{3}{2}$ by Feireisl--Novotný--Petzeltová \cite{FeireislNovotnyPetzeltova2001} and further to $\gamma > 1$ by Jiang--Zhang \cite{JiangZhang2001} for the spherically symmetric case. Local well-posedness of strong solutions, in the presence of vacuum, was proved  for the isentropic case by Salvi--Stras$\breve{k}$raba \cite{Salvi-Strav1993}, Choe--Kim \cite{ChoeKim2003jde}, Cho--Choe--Kim \cite{ChoChoeKim2004}, Cho--Kim \cite{ChoKim2006manscrupta}. It should be noted that the strong solutions obtained in \cite{Salvi-Strav1993,ChoeKim2003jde,ChoChoeKim2004,ChoKim2006manscrupta} were constructed in homogeneous Sobolev spaces. In particular, it is $\sqrt{\rho} u$, rather than $u$ itself, that belongs to $L^{\infty}(0,T;L^2)$. Global well-posedness of strong solutions to the isentropic compressible Navier-Stokes equations, with small energy but allowing large oscillations and vacuum was first proved by Huang--Li--Xin \cite{HuangLiXin2012} and later generalized by the authors in \cite{HuangLi2018ARMA,Li2020Scaling,WenZhu2017SIAM,Wen2025Scaling} and so on.
	
	When the viscosity depends on the density but remains non-degenerate, that is the viscosity coefficients have positive lower bound, a pioneering global well-posedness result was established by Vaigant--Kazhikhov \cite{VaigantKazhikhov1995} in which  the two-dimensional isentropic compressible Navier--Stokes equations with non-vacuum and with constant positive shear viscosity $\mu>0$ and density-dependent bulk viscosity $\lambda(\rho)=\rho^\beta$ ($\beta>3$) were studied. The result was extended to contain vacuum   in \cite{JiuWangXin2014JMFM} and the index of $\beta$   was  improved in  \cite{HuangLi2016JMPA,HuangLi2022SIAM,JiuWangXin2018PhysD}, see \cite{DingWenZhu2011, LiLiang2014, LiLuWang2021, FanLiLi2022ARMA, HuangSuYanYu2024JDE} for further and related investigations.   In particular, for the Cauchy  problem of the one-dimensional isentropic compressible Navier-Stokes equations with  constant viscosity, Liang--Lu
	\cite{LiangLu2015}  obtained global classical solutions with large initial
	data and far-field vacuum under suitable weighted assumptions on the initial
	density.  For the Cauchy  problem of the one-dimensional isentropic compressible Navier-Stokes equations with degenerate viscosity $\mu(\varrho)=\varrho^\delta (0<\delta\leq1)$,  the global well-posedness was studied in
	\cite{CaoLiZhu2022, CaoJiangXi2025, JiuXiangZhang2026,MelletVasseur2008}.
	
	On the other hand, vacuum may  lead to the breakdown of the classical
	solutions. Xin \cite{Xin1998} proved the finite-time blow-up of smooth
	solutions with compactly supported initial density. Rozanova \cite{Rozanova2008} showed that the smooth solutions with fast decay at the far field may blow up in finite time. Li--Wang--Xin
	\cite{LiWangXin2019} proved that the $L^2$-integrability of the velocity is lost
	immediately if the initial density has compact support. Further studies are referred to
	\cite{XinYan2013,LiYaoYu2022,CaoLiYu2025}.
	These results indicate that the far-field decay rate of the density may play
	an essential role in the propagation of regularity of the velocity in inhomogeneous Sobolev spaces. Recently,  the relationships between the bounded entropy and the decay rate of the density at far field were studied in a series of interesting works by Li--Xin  \cite{LiXin2020, LiXin2022, LiXin2024}.  These lead us to ask whether the propagation of $L^2$-integrability for the velocity may break down if the density  decays fast at far field.
	
	In this paper, we are concerned with the Cauchy problem
	for the one-dimensional isentropic compressible Navier--Stokes equations with density-dependent viscosity
	$\mu(\varrho)=1+\varrho^\beta (\beta \geq 0)$
	and far-field vacuum.  Two main results will be proved. Firstly, We  prove the global
	existence and uniqueness of strong solutions without imposing any spatial
	weight, which extends the result by Liang--Lu \cite{LiangLu2015} obtained under
	spatially weighted assumptions on the initial data. Interior vacuum is allowed in our result. Secondly, we prove that, for slowly decaying initial densities, the velocity belongs to $L^2(0,T;L^2(\mathbb{R}))$ if the initial velocity belongs to $L^2(\mathbb{R})$, while for fast decaying initial densities, the $L^2$-integrability of the velocity is lost instantaneously.   This extends the one-dimensional isentropic
	non-existence result of Li--Wang--Xin \cite{LiWangXin2019} in which the initial density is required to have compact support. Also, our result provides an one-dimensional counterpart  studied by Rozanova \cite{Rozanova2008}, which shows that the smooth solutions may blow up in finite time if the solutions decay very fast at far field.

	Let $y$ be the Lagrangian coordinate and define the coordinate transform (so-called flow map)
	between $y$ and the Eulerian coordinate $x$ by
	$x=\eta(y,t)$, satisfying
	\begin{equation}\label{flowmap}
		\left\{
		\begin{array}{l}
			\partial_t\eta(y,t)=u(\eta(y,t),t),\\
			\eta(y,0)=y.
		\end{array}
		\right.
	\end{equation}
	Denote
	\begin{equation*}
		\varrho(y,t):=\rho(\eta(y,t),t),\quad v(y,t):=u(\eta(y,t),t), \quad \pi(y,t) := p(\eta(y,t),t)= \varrho^{\gamma}(y,t),  \label{newunknown}
	\end{equation*}
	and
	\begin{equation*}
		J:= J(y,t)=\eta_y(y,t),
	\end{equation*}
	which is the Jacobian of $\eta(y,t)$.  Then, in the Lagrangian coordinates, the system \eqref{eq1} becomes
	\begin{align}\label{eq2}
		\begin{cases}
			&J_t=v_y,\\
			&\varrho_0 v_t + \pi_y = \left(\frac{\mu(\varrho)}{J}v_y\right)_y.
		\end{cases}
	\end{align}
	Moreover, it deduces that \begin{equation*}
		J\varrho=\varrho_0.\label{LCNSJ}
	\end{equation*}
	
	The corresponding initial data of \eqref{eq2} are imposed as
	\begin{align}\label{initial lag}
		(J,v)|_{t=0}=(1,v_0),
	\end{align}
	and far-field behavior is given by
	\begin{align}\label{far field behavior lag}
		\varrho \to 0, \ {\rm as}\ \  |y| \to \infty.
	\end{align}
	
	If we denote the effective viscous flux by
	\begin{align}\label{effective flux}
		G:=\mu(\varrho) \frac{v_y}{J}-\pi,
	\end{align}
	then the system \eqref{eq2} reads as
	\begin{align}\label{eq3}
		\begin{cases}
			&J_t=v_y,\\
			&\varrho_0 v_t - G_y = 0.
		\end{cases}
	\end{align}
	
	Before stating our main results, we introduce some notations and definitions.
	
	For integers \(k\ge 1\) and \(1\le p\le\infty\), we denote by \(L^p(\mathbb R)\) and \(W^{k,p}(\mathbb R)\) the standard Lebesgue and Sobolev spaces, respectively, and write \(H^k(\mathbb R)=W^{k,2}(\mathbb R)\).
	
	A strong solution to \eqref{eq1} and \eqref{eq2} is defined respectively as follows.
	\begin{definition}\label{definition euler}
		Let $T\in(0,\infty)$. we call a pair $(\rho,u)$  a
		strong solution to the system \eqref{eq1} with initial data
		\eqref{initial euler} provided that
		regularity:
		\begin{align}\label{eulerian strong regularity}
			\begin{cases}
				&0\leq \rho\in C([0,T];L^1(\mathbb{R})\cap H^2(\mathbb{R})),\\
				&\rho_t\in C([0,T];L^2(\mathbb{R})),\\
				&\sqrt{\rho}\,u\in C([0,T];L^2(\mathbb{R})),\\
				&u_x\in C([0,T];H^1(\mathbb{R}))
				\cap L^2(0,T;H^2(\mathbb{R})),\\
				&\sqrt{\rho}\,\dot{u}\in L^\infty(0,T;L^2(\mathbb{R})),\\
				&\rho^\gamma\in C([0,T];H^2(\mathbb{R})) \ \text{and}\   \rho^\beta \in C([0,T];H^2(\mathbb{R})) \  \text{if}\  \beta>0 ,
			\end{cases}
		\end{align}
		where $\dot{u}:=u_t+uu_x$
		denotes the material derivative.
		Moreover, $(\rho,u)$ satisfies the system \eqref{eq1}
		almost everywhere in $\mathbb{R}\times(0,T)$, and the initial data
		\eqref{initial euler} hold almost everywhere in $\mathbb{R}$.
	\end{definition}
	
	\begin{definition}\label{definition lagrangian}
		Let $T\in(0,\infty)$. We call a  pair $(J,v)$ a strong solution to the system \eqref{eq2} with initial data \eqref{initial lag} provided that
		\begin{align}\label{lagrangian strong regularity}
			\begin{cases}
				&\inf_{y \in \mathbb{R},\, t \in (0,T)} J(y,t) > 0, \quad J-1 \in C([0,T];H^2(\mathbb{R})), \\
				&J_t \in C([0,T];H^1(\mathbb{R})),\quad \sqrt{\varrho_0} v \in C([0,T];L^2(\mathbb{R})), \\
				&v_y \in C([0,T];H^1(\mathbb{R}))\cap L^2(0,T;H^2(\mathbb{R})),\quad \sqrt{\varrho_0}\,v_t \in L^{\infty}(0,T;L^2(\mathbb{R})) \\
				&\varrho^{\gamma} \in C([0,T];H^2(\mathbb{R})) \ \text{and}\   \varrho^\beta \in C([0,T];H^2(\mathbb{R})) \  \text{if}\  \beta>0.
			\end{cases}
		\end{align}
		Moreover, $(J,v)$ satisfies the system \eqref{eq2} almost everywhere in $\mathbb{R}\times(0,T)$, and the initial data \eqref{initial lag} hold almost everywhere in $\mathbb{R}$.
	\end{definition}
	
	\begin{remark}
		When $\beta=0$ (the viscosity is a constant),  the strong solution is similarly defined as in Definition \ref{definition euler} and \ref{definition lagrangian} respectively, in which the
		condition $\varrho^\beta \in C([0,T];H^2(\mathbb{R})) $ is not required.
	\end{remark}
	
	Now we are ready to state our main results. Our first result concerns the global well-posedness of the system \eqref{eq2} subject to the initial data \eqref{initial lag}.
	\begin{theorem}\label{thm1}
		Let $\beta > 0$, $\gamma > 1$. Assume that
		\begin{align}\label{thm initial data}
			\begin{cases}
				& 0 \leq \varrho_0 \in L^1(\mathbb{R}) \cap H^2(\mathbb{R}),\\
				&\varrho^{\beta}_0 \in H^2(\mathbb{R}), \quad \varrho^{\gamma}_0 \in H^2(\mathbb{R}), \\
				& \sqrt{\varrho_0} v_0 \in L^2(\mathbb{R}), \quad v'_0 \in H^1(\mathbb{R}),
			\end{cases}
		\end{align}
		together with
		\begin{align}\label{v_0 far field condition}
			\lim_{|y|\to \infty} v_0(y) = 0,
		\end{align}
		and
		\begin{align}\label{decay condition}
			|\varrho'_0| \leq K_0 \sqrt{\varrho_0}
		\end{align}
		for some constant $K_0>0$. 	Assume also that there exists a function $g \in L^2(\mathbb{R})$ such that the compatibility condition
		\begin{align}\label{compatibility condition lag}
			(\mu(\varrho_0)v'_0)' - \pi'_0 = \sqrt{\varrho_0} g
		\end{align}
		holds.
		
		Then, for any $T>0$, the system \eqref{eq2} with initial data \eqref{initial lag} admits a unique global strong solution $(J,v)$ as in Definition  \ref{definition lagrangian}.
	\end{theorem}
	Our second result shows that the strong solution obtained in Theorem \ref{thm1} will satisfy $v \in L^2(0,T;L^2(\mathbb{R}))$ if the density decays slowly at far field, which is
	\begin{theorem}\label{thm1+}
		Under assumptions in Theorem \ref{thm1}, if $\varrho_0$ satisfies
		\begin{align}\label{thm slow decay and v-0 L2}
			\big| \left( \frac{1}{\sqrt{\varrho_0}} \right)'(y) \big| \leq K_1
		\end{align}
		for some  $K_1>0$ and all $y \in \mathbb{R}$, then the solution presented in Theorem \ref{thm1} satisfies
		\begin{align}\label{thm v regularity}
			v \in L^2(0,T;L^2(\mathbb{R})),
		\end{align}
		provided that  $v_0 \in L^2(\mathbb{R})$.
	\end{theorem}		
	
	Our third result shows that  the
	$L^2$-integrability of the velocity is lost instantaneously provided that the density decays fast at far field, even if $v_0\in L^2(\mathbb{R})$. To state the result more precisely, we define, for $y\in \mathbb{R}$,
	\begin{align}\label{tail mass H definition}
		H(y)
		=
		\int_y^\infty
		\varrho_0(s) ds,
	\end{align}
	\begin{align}\label{initial right tail momentum definition}
		\mathcal M_0(y)
		=
		\int_y^\infty
		\varrho_0(s)v_0(s) ds,
	\end{align}
	and
	\begin{align}\label{lambda and tail ratio definition}
		\lambda_0(y)=-\bigl(\log\varrho_0(y)\bigr)_y
		=
		-\frac{\varrho_{0y}(y)}{\varrho_0(y)},
		\qquad
		\mathfrak r_0(y)=-\bigl(\log H(y)\bigr)_y
		=
		\frac{\varrho_0(y)}{H(y)}.
	\end{align}
	Here $\lambda_0$ measures the local relative decay rate of the
	density, whereas $\mathfrak{r}_0$ measures the relative decay rate of the
	accumulated far-field mass.	
	
	Then, we have			
	
	\begin{theorem}
		\label{thm3:instantaneous-loss}
		Let $(\varrho, v)$ be the strong solution as in Theorem \ref{thm1}.	Assume that there exist $R_0>e$ and $C_0>0$ such that
		\begin{align}\label{eventual positivity rho0}
			\varrho_0(y)>0,
			\qquad
			y\geq R_0.
		\end{align}
		Assume further that
		\begin{align}\label{finite first moment condition}
			\int_{R_0}^\infty
			y\varrho_0(y) dy
			<\infty,
		\end{align}
		\begin{align}\label{initial right tail momentum sign}
			\mathcal M_0(y)\geq0,
			\qquad
			y\geq R_0
		\end{align}
		and
		\begin{align}\label{tail regularity comparison}
			\frac12\lambda_0(y)
			\leq
			\mathfrak r_0(y)
			\leq
			C_0\lambda_0(y),
			\qquad
			y\geq R_0.
		\end{align}

		Then there exists $T_*\in(0,T]$ such that
		\begin{align}\label{instantaneous velocity not L2}
			v(\cdot,t)\notin L^2(\mathbb R)
		\end{align}
		for any $t \in (0,T_*)$.
		In particular, we have
		\begin{align}\label{velocity not spacetime L2}
			v\notin
			L^2(0,t;L^2(\mathbb R))
		\end{align}
		for any $t \in (0,T_*)$, even if $v_0\in L^2(\mathbb R)$.
	\end{theorem}
	
	\begin{remark}\label{remark1.2}
		When $\beta=0$ (the viscosity coefficient is  constant), the results in Theorems \ref{thm1},  \ref{thm1+} and \ref{thm3:instantaneous-loss} hold true, in which the regularities
		involving $\varrho_0^\beta$ and $\varrho^\beta$ are not required.
		In Theorem \ref{thm1},  the assumptions $\varrho_0^\beta,\varrho_0^\gamma\in H^2(\mathbb R)$ are addressed for convenience. In fact,  the condition $\varrho_0\in H^2(\mathbb R)$  implies that $\varrho_0^q\in H^2(\mathbb R)$ for any $q\geq1$. However, when $0<\beta<1$, the condition $\varrho_0^\beta\in H^2(\mathbb R)$ is indeed required.
	\end{remark}
	
	\begin{remark}
		The condition \eqref{decay condition} can be regarded as a structural regularity
		condition rather than a far-field decay assumption.		For instance, functions of the forms
		$\frac{A}{(1+y^2)^\ell}$ and
		$e^{-(1+y^2)^\delta}$		satisfy \eqref{decay condition} for any $A,\ell,\delta>0$.
	\end{remark}
	
	\begin{remark}
		In Theorem \ref{thm1}, interior vacuum is permitted. For instance,
		$\varrho_0=\phi^2$ with $\phi\in W^{1,\infty}(\mathbb R)$, then
		$|\varrho_{0y}|
		\leq
		2\|\phi_y\|_{L^\infty}\sqrt{\varrho_0}$,
		and $\phi$ may vanish on nonempty subsets of $\mathbb R$.
	\end{remark}

	\begin{remark}\label{remark algebra-decay}
		The far-field decay rates of the density  required  in Theorem~\ref{thm1+}
		and Theorem~\ref{thm3:instantaneous-loss} are sharp. For instance, if we take
		\begin{align}\label{algebra-decay}
			\varrho_0(y) = (1+y^2)^{-\frac{\ell}{2}},
		\end{align}
		then the condition \eqref{thm slow decay and v-0 L2} in Theorem~\ref{thm1} is satisfied when
		$\ell\leq2$,
		the conditions \eqref{eventual positivity rho0}-\eqref{tail regularity comparison} in Theorem~\ref{thm3:instantaneous-loss} are satisfied when $\ell>2$. Consequently, under assumptions of Theorem \ref{thm1},
		the $L^2$-integrability of
		the velocity can be propagated from the initial data when $\ell\leq2$, while the $L^2$-integrability
		of the velocity is lost instantaneously when $\ell>2$.
		
	\end{remark}
	
	\begin{remark}\label{remark initial density example}
		If we take the following initial density profiles
		\begin{align}
			&\varrho_0(y)
			=
			\frac{1}
			{(1+y^2)[\log(e+y^2)]^q}, \label{density-decay2}
			\qquad
			q>1,\\
			&\varrho_0(y)
			=
			e^{-a(1+y^2)^{\frac p2}},
			\qquad
			a>0,\quad p>0,\label{density-decay3}
		\end{align}
		then we can verify that the conditions \eqref{eventual positivity rho0}-\eqref{tail regularity comparison} in Theorem~\ref{thm3:instantaneous-loss} are satisfied as well.
		
		However, it is subtle to verify  the condition  $\varrho_0^\beta\in H^2(\mathbb R)$, required in Theorem \ref{thm1}, for the initial density profiles \eqref{algebra-decay}--\eqref{density-decay3}, especially when $0<\beta<\frac14$.  We point out that the initial profiles of \eqref{algebra-decay}--\eqref{density-decay3} with $\ell>2$ guarantee the condition  $\varrho_0^\beta\in H^2(\mathbb R)$ provided $\beta=0$ or $\beta>\frac14$.
	\end{remark}
	
	\begin{remark}
		There exists a broad class of the initial data $(\varrho_0,v_0)$ satisfying the conditions in Theorem \ref{thm1+} or in Theorem \ref{thm3:instantaneous-loss}.  For example, we can choose a nontrivial non-negative initial velocity $v_0\in C_c^\infty(\mathbb R)$ such that
		\[
		\operatorname{supp} v_0\subset [a,b],
		\qquad R_0<a<b.
		\]
		And we can choose the initial density as follows.
		\begin{enumerate}[(i)]
			\item \textit{Slowly decaying densities
				(Theorem \ref{thm1+}).}
			For the algebraic profile \eqref{algebra-decay},
			the initial data $(\varrho_0,v_0)$ satisfies the assumptions of Theorem \ref{thm1+},
			when
			\begin{align*}
				\begin{cases}
					1<\ell\leq 2, & \beta=0,\\[2pt]
					\max\left\{1,\dfrac{1}{2\beta}\right\}
					<\ell\leq 2, & \beta>\dfrac14.
				\end{cases}
			\end{align*}
			
			\item \textit{Rapidly decaying densities
				(Theorem \ref{thm3:instantaneous-loss}).}
			For $\beta=0$ or $\beta>\frac14$, the
			density profiles \eqref{algebra-decay}--\eqref{density-decay3}
			with the initial velocity $v_0$,
			satisfy the assumptions of
			Theorem \ref{thm3:instantaneous-loss}.
		\end{enumerate}
		
	\end{remark}
	
	\begin{remark}
		
		The two inequalities in \eqref{tail regularity comparison} are  independent, even when the condition \eqref{finite first moment condition} is imposed and the density is strictly monotone in the right far field. This is illustrated by the following two examples.
		
		The initial density profile
		\[
		\varrho_0(y)=e^{-y}\left(1+\frac{7}{10}\sin y\right)
		\]
		satisfies \eqref{finite first moment condition} and the upper bound in \eqref{tail regularity comparison}, but fails to satisfy the lower bound.
		
		The initial density profile
		\[
		\varrho_0(y)=\frac1y\exp\bigl(-y+\phi(y)\bigr),\qquad
		\phi(y)=\frac{2}{3N}\sin(Ny)+\frac{1}{6N}\sin(2Ny),\quad N=12,
		\]
		satisfies \eqref{finite first moment condition} and the lower bound in \eqref{tail regularity comparison}, but fails to satisfy the upper bound.
		
		Both profiles are defined for sufficiently large positive $y$ and can be smoothly extended to admissible initial densities on $\mathbb R$.
		
	\end{remark}

	\begin{remark}
		The result of Theorem \ref{thm3:instantaneous-loss} holds true if the assumptions are imposed
		on the left far field. More precisely, for $y\leq -R_0$, define
		\begin{align*}
			H_-(y)
			=
			\int_{-\infty}^y\varrho_0(s) ds,
			\qquad
			\lambda_0^-(y)
			=
			\frac{\varrho_{0y}(y)}{\varrho_0(y)},
			\qquad
			\mathfrak r_0^-(y)
			=
			\frac{\varrho_0(y)}{H_-(y)}.
		\end{align*}
		If
		\begin{align*}
			\int_{-\infty}^{-R_0}
			|y|\varrho_0(y)\,dy<\infty,
			\qquad
			\frac12\lambda_0^-(y)
			\leq
			\mathfrak r_0^-(y)
			\leq
			C_0\lambda_0^-(y),
		\end{align*}
		and
		\begin{align*}
			-\int_{-\infty}^y
			\varrho_0(s)v_0(s) ds
			\geq0,
			\qquad
			y\leq-R_0,
		\end{align*}
		then the result in Theorem \ref{thm3:instantaneous-loss} follows. Indeed, it can be proved  by the reflection $y\mapsto-y$.
	\end{remark}
	
	Finally, based on Theorems \ref{thm1}, \ref{thm1+} and \ref{thm3:instantaneous-loss} and the flow map \eqref{flowmap}, we obtain the global well-posedness and instantaneous loss of the $L^2$-integrability of the velocity to the system \eqref{eq1} with initial data \eqref{initial euler} in Eulerian coordinates, which can be stated as
	\begin{coro}\label{coro1}
		Let $\beta > 0$, $\gamma > 1$. Assume that the initial data $(\rho_0, u_0)$ satisfies
		\begin{align}\label{thm initial data euler}
			\begin{cases}
				&0 \leq \rho_0 \in L^1(\mathbb{R})\cap H^2(\mathbb{R}),\\ &\rho^{\beta}_0 \in H^2(\mathbb{R}), \quad \rho^{\gamma}_0 \in H^2(\mathbb{R}),\\
				&\sqrt{\rho_0} u_0 \in L^2(\mathbb{R}), \quad u'_0 \in H^1(\mathbb{R}),
			\end{cases}
		\end{align}
		together with
		\begin{align}
			\lim_{|x|\to \infty} u_0(x) = 0.
		\end{align}
		Assume that \eqref{decay condition} is satisfied and the compatibility condition
		\begin{align}
			(\mu(\rho_0)u_{0x})_x - p_{0x} = \sqrt{\rho_0} g
		\end{align}
		holds, where $g \in L^2(\mathbb{R})$. 
		
		Then, it holds that\\
		(i) For any $T>0$, the system \eqref{eq1} with initial data \eqref{initial euler} admits a unique global strong solution as in Definition  \ref{definition euler};\\
		(ii) Assume in addition that
		\begin{align}\label{thm slow decay and u-0 L2 euler}
			\big| \left( \frac{1}{\sqrt{\rho_0}} \right)'(x) \big| \leq K_1, \quad \forall x \in \mathbb{R} \quad \text{and} \quad u_0 \in L^2(\mathbb{R}),
		\end{align}
		for a positive constant $K_1$, then
		\begin{align}\label{thm u regularity}
			u \in L^2(0,T;L^2(\mathbb{R})).
		\end{align}
		(iii) Assume instead that \eqref{eventual positivity rho0}--\eqref{tail regularity comparison} and $u_0 \in L^2(\mathbb{R})$ hold, then there exists $T_* \in (0,T]$ such that
		\begin{align}\label{instantaneous velocity not L2 euler}
			u(\cdot,t) \notin L^2(\mathbb{R}) 
		\end{align}
		for any $t \in (0,T_*)$. In particular, we have
		\begin{align}\label{velocity not spacetime L2 euler}
			u \notin L^2(0,t;L^2(\mathbb{R}))
		\end{align}
		for any $t \in (0,T_*)$, even if $u_0 \in L^2(\mathbb{R})$.
	\end{coro}
	\begin{remark}
		The  results in Corollary  \ref{coro1} hold in the case  $\beta=0$, similar as in Remark \ref{remark1.2}.
	\end{remark}
	\begin{remark}
		The assumptions in (iii) of Corollary \ref{coro1} are stated in Theorem \ref{thm3:instantaneous-loss}. Since the initial Lagrangian map is the identity, the Eulerian and Lagrangian initial data coincide under  $(\varrho_{0},v_0,J_0)=(\rho_0,u_0,1)$.
	\end{remark}
	
	We now explain  the key ideas of our analysis. To prove Theorem \ref{thm1} and Theorem \ref{thm1+}, motivated by the Lagrangian approach of a series of works by Li and Li--Xin
	\cite{Li2019Heat,Li2020Nonheat,LiXin2020,LiXin2022,LiXin2023} and Danchin \cite{Danchin2014},
	we reformulate the system in the  Lagrangian coordinates. In this
	framework, the higher-order estimates can be closed in terms of $J$, $v_y$,
	the effective viscous flux $G$, and their derivatives, without requiring any
	global $L^p$ estimate of the velocity and the spatially
	weighted assumptions.
	
	One of  difficulties in proving Theorem \ref{thm3:instantaneous-loss} lies in the density with far-field vacuum.
	Since there is no vacuum boundary, the
	arguments developed in \cite{LiWangXin2019} for compactly supported densities can not be applied
	directly. Our approach is inspired by the scaling-transform argument of
	Li--Xin \cite{LiXin2024}, whose basic idea is to transform the far-field
	vacuum into a finite degenerate boundary and then exploit a Hopf-type
	lemma to deduce a contradiction. The transformation used in this paper is  adapted to the
	remaining tail mass of the density. 	More precisely, let
	$
	H(y)
	=
	\int_y^\infty
	\varrho_0(s) ds,
	\
	K(y)
	=
	\int_y^\infty
	H(s) ds.
	$
	The quantity $K$ measures the accumulated remaining mass at the far field.
	We introduce the transformation
	$
	z=\mathcal Z(y)
	:=
	K(y)+y^{-1/2},
	$
	which  maps the far-field vacuum $y=+\infty$ to the finite
	boundary $z=0$. The term $K$ is introduced so that the terms involving the first-order derivatives in the transformed equation has a favorable sign and, more importantly, dominates the  coefficient depending time in the form required by the Hopf-type lemma, while the additional term $y^{-1/2}$ ensures that
	$\mathcal Z\notin L^2(R_0,\infty)$.
	
	On the other hand, the momentum equation yields a parabolic equation for $\mathcal M(y,t)
	=
	\int_y^\infty
	\varrho_0(s)v(s,t) ds$,
	with a
	strictly positive pressure source, which allows us to propagate the
	positivity of $\mathcal M(y,t)$ for all sufficiently large $y$ if  $\mathcal M_0=\mathcal M(y,0)\ge 0$ for $y\ge R_0$ by the maximum principle. We then normalize $\mathcal M$ by  setting
	$
	\Phi(y,t)
	=
	\frac{\mathcal M(y,t)}{H(y)},
	$
	which satisfies
	\begin{equation}\label{Phi-equation}
		\Phi_t
		-
		\frac{\mu(\varrho)}{J\varrho_0}
		\left[
		\Phi_{yy}
		+
		\left(
		\lambda_0-2\mathfrak r_0
		\right)\Phi_y
		\right]
		=
		\frac{\pi}{H}.
	\end{equation}
	The condition
	$\mathfrak r_0\geq\frac12\lambda_0$ in \eqref{tail regularity comparison} guarantees 	$\lambda_0-2\mathfrak r_0\leq0$.
	
	Under the change of variables $z=\mathcal Z(y), W(z,t)=\Phi(y,t)$, it yields
	$$
	-W_{zz}
	+
	A(z,t)W_t
	+
	B(z,t)W_z
	=
	F(z,t)>0,
	$$
	where  the coefficient functions
	$
	B(z,t)\leq0,
	\
	A(z,t)\leq C(-B)
	$
	with $C>0$ an absolute constant and the source term $F(z,t)>0$ follows from \eqref{Phi-equation}.
	Note that although $A(z,t)$ could be
	unbounded near the degenerate boundary, the estimate $A(z,t)\leq C(-B)$ makes it available to apply the  Hopf-type lemma (Lemma \ref{lem:hopf-general-drift}) to obtain
	$
	\frac{\mathcal M(y,t)}{H(y)}
	\gtrsim
	\mathcal Z(y)
	$
	for  every fixed $t\in(0,T_*)$ and all sufficiently large $y$. It concludes that $\frac{\mathcal M(y,t)}{H(y)}\notin L^2(R_0,\infty)$ due to the fact $\mathcal Z\notin L^2(R_0,\infty)$. On the other hand, we define a new operator
	$
	(\mathcal Tf)(y)
	=
	\frac1{H(y)}
	\int_y^\infty
	\varrho_0(s)f(s)\ ds.
	$
	We will prove that the operator is bounded on $L^2(R_0,\infty)$ under the  condition
	$\mathfrak r_0\leq C_0\lambda_0$ in \eqref{tail regularity comparison}. Since
	$
	\frac{\mathcal M}{H}
	=
	\mathcal Tv,
	$
	the assumption $v(\cdot,t)\in L^2(\mathbb R)$ would imply
	$\frac{\mathcal M(\cdot,t)}{H}\in L^2(R_0,\infty)$, which is contradiction with the fact $\frac{\mathcal M(y,t)}{H(y)}\notin L^2(R_0,\infty)$.  This proves the instantaneous loss of the
	$L^2$-integrability of the velocity and finish the proof of Theorem \ref{thm3:instantaneous-loss}.
	
	The paper is organized as follows. Section 2 collects some elementary facts and inequalities for later use. In Section 3, we establish a priori estimates that are uniform with respect to the lower bound of the density and the size of the spatial interval, and then prove the global existence of strong solutions on bounded intervals away from vacuum. In Section 4, we construct suitable approximate solutions and carry out the domain-expansion argument to prove Theorem~\ref{thm1}. In Section 5, we consider the case of rapidly decaying density at the far field and prove the instantaneous loss of the $L^2$-integrability of the velocity. Finally, in Section 6, we return to the Eulerian coordinates and establish the global well-posedness and instantaneous loss of the $L^2$-integrability of the velocity of the corresponding Eulerian solution.
	
	\section{Preliminaries}
	This section collects several basic facts and useful inequalities  needed later.
	We first recall a Poincaré-type inequality which is valid on bounded domains.
	\begin{lemma}\cite{Feireisl2004}
		\label{poincare-type ineq}
		Let $v \in W^{1,2}(\Omega)$, and let $\rho$ be a nonnegative function satisfying
		\begin{align}
			0 < M \leq \int_{\Omega} \rho \, dx,
			\qquad
			\int_{\Omega} \rho^{\gamma} \, dx \leq E_0,
		\end{align}
		where $\Omega \subset \mathbb{R}^N$ is a bounded domain and $\gamma > 1$.
		Then there exists a positive constant $c=c(\Omega,E_0,M)$ such that
		\begin{align}
			\|v\|_{L^2(\Omega)}^2
			\leq
			c(\Omega,E_0,M)
			\left(
			\|\nabla_x v\|_{L^2(\Omega)}^2
			+
			\int_{\Omega} \rho |v|^2 \, dx
			\right).
		\end{align}
	\end{lemma}
	Next, we recall an interpolation  inequality on bounded intervals, with a constant independent of the endpoints.
	\begin{lemma} \cite{LiXin2024} \label{lemma GN bounded interval}
		Let $I=(\alpha_0,\beta_0)\subset\mathbb{R}$. For any
		$f\in H^1(I)$ and $p\in[2,\infty]$, it holds that
		\begin{align}\label{GN bounded interval}
			\|f\|_{L^p(I)}
			\leq C
			\left[
			(\beta_0-\alpha_0)^{\frac{1}{p}-\frac{1}{2}}
			\|f\|_{L^2(I)}
			+
			\|f\|_{L^2(I)}^{\frac{1}{2}+\frac{1}{p}}
			\|f_y\|_{L^2(I)}^{\frac{1}{2}-\frac{1}{p}}
			\right],
		\end{align}
		where $C$ is a positive constant depending only on $p$ and is
		independent of $\alpha_0$ and $\beta_0$.
		
		In particular, if $\beta_0-\alpha_0\geq1$, then
		\begin{align}\label{GN bounded interval uniform}
			\|f\|_{L^p(I)}
			\leq C
			\left[
			\|f\|_{L^2(I)}
			+
			\|f\|_{L^2(I)}^{\frac{1}{2}+\frac{1}{p}}
			\|f_y\|_{L^2(I)}^{\frac{1}{2}-\frac{1}{p}}
			\right],
			\qquad p\in[2,\infty],
		\end{align}
		where $C$ depends only on $p$.
	\end{lemma}
	
	We conclude this section with the following elementary approximation lemma, which will be used  to justify the convergence of  the approximation of the initial density.
	\begin{lemma}\label{lem power approximation}
		Let $r>0$, and let $f\geq0$, $\omega>0$ satisfy
		\begin{align}
			f, f^r,  \omega, \omega^r\in H^2(\mathbb R),
		\end{align}
		where $f^r$ and $\omega^r$ mean the $r$-th order of $f$ and $\omega$ respectively.
		
		For $\varepsilon>0$, set
		$
		f_\varepsilon:=f+\varepsilon\omega.
		$
		Then
		\begin{align}\label{power approximation H2}
			f_\varepsilon^r
			\longrightarrow f^r
			\quad\text{ in }H^2(\mathbb R)
		\end{align}
		as $\varepsilon\to0$.
	\end{lemma}
	
	\begin{proof}
		Since $H^2(\mathbb R)\hookrightarrow C^1(\mathbb R)$ and $f \geq0$, we have $f_y=0$ on $\{f=0\}$.
		
		For any $\delta>0$, we have
		\begin{align*}
			\int_{\mathbb R}
			\frac{|f_y|^4}{(f+\delta)^2}\,dy
			&=
			-\int_{\mathbb R}
			f_y^3
			\left(\frac{1}{f+\delta}\right)_y\,dy\\
			&=
			3\int_{\mathbb R}
			\frac{f_y^2 f_{yy}}{f+\delta}\,dy\\
			&\leq
			3\left(
			\int_{\mathbb R}
			\frac{|f_y|^4}{(f+\delta)^2}\,dy
			\right)^{1/2}
			\|f_{yy}\|_{L^2},
		\end{align*}
		which implies
		\begin{align}\label{power approximation quotient estimate}
			\left\|
			\frac{|f_y|^2}{f+\delta}
			\right\|_{L^2}
			\leq
			3\|f_{yy}\|_{L^2}.
		\end{align}
		
		Now define
		$Q_f:=\frac{|f_y|^2}{f}$ on $\{f>0\}$ and $Q_f:=0$ on $\{f=0\}$. Since $f_y=0$ on $\{f=0\}$, we have
		\begin{align*}
			\frac{|f_y|^2}{f+\delta}
			\to Q_f
			\qquad\text{a.e. in }\mathbb R
		\end{align*}
		as $\delta\to0$. Hence, letting $\delta\to0$ and using Fatou lemma, we obtain
		\begin{align}\label{power approximation quotient}
			\|Q_f\|_{L^2}
			\leq
			3\|f_{yy}\|_{L^2}.
		\end{align}
		
		The proof in the case $r=1$ is immediate.
		In the case $r>1$, since $f_\varepsilon\to f$ in $H^2(\mathbb R)$, the Sobolev
		embedding implies that
		\begin{align*}
			f_\varepsilon\to f
			\qquad\text{in }L^\infty(\mathbb R), \qquad \text{as} \  \epsilon \to 0.
		\end{align*}
		Hence, we obtain
		\begin{align*}
			f_\varepsilon^r\to f^r
			\quad\text{in }L^2(\mathbb R), \quad \text{as} \  \epsilon \to 0
			\qquad
			(f_\varepsilon^r)_y\to (f^r)_y
			\quad\text{in }L^2(\mathbb R), \quad \text{as} \  \epsilon \to 0.
		\end{align*}
		Moreover,
		\begin{align*}
			\frac{|(f_\varepsilon)_y|^2}{f_\varepsilon}
			\leq Q_f+\varepsilon Q_\omega.
		\end{align*}
		On $\{f>0\}$, the left-hand side converges pointwise to $Q_f$, while
		on $\{f=0\}$ we have $f_y=0$ and hence
		\begin{align*}
			\frac{|(f_\varepsilon)_y|^2}{f_\varepsilon}
			=
			\varepsilon Q_\omega
			\to0=Q_f, \quad \text{as} \  \epsilon \to 0.
		\end{align*}
		Thus we have
		\begin{align*}
			\frac{|(f_\varepsilon)_y|^2}{f_\varepsilon}
			\to Q_f, \quad\text{a.e. in }\mathbb R, \quad \text{as} \  \epsilon \to 0.
		\end{align*}
		Since, for
		$0<\varepsilon\leq1$,
		\begin{align*}
			\left|
			\frac{|(f_\varepsilon)_y|^2}{f_\varepsilon}-Q_f
			\right|
			\leq 2Q_f+Q_\omega\in L^2(\mathbb R),
		\end{align*}
		the dominated convergence theorem yields
		\begin{align*}
			\frac{|(f_\varepsilon)_y|^2}{f_\varepsilon}
			\to Q_f
			\qquad\text{in }L^2(\mathbb R), \quad \text{as} \  \epsilon \to 0.
		\end{align*}
		Using
		\begin{align*}
			(f_\varepsilon^r)_{yy}
			=
			rf_\varepsilon^{r-1}(f_\varepsilon)_{yy}
			+
			r(r-1)f_\varepsilon^{r-1}
			\frac{|(f_\varepsilon)_y|^2}{f_\varepsilon},
		\end{align*}
		we obtain
		\begin{align*}
			(f_\varepsilon^r)_{yy}\to G
			\qquad\text{in }L^2(\mathbb R), \quad \text{as} \  \epsilon \to 0,
		\end{align*}
		for some $G\in L^2(\mathbb R)$. Since
		$f_\varepsilon^r\to f^r$ in $L^2(\mathbb R)$, it concludes that $G=(f^r)_{yy}$. Hence
		$f_\varepsilon^r\to f^r$ in $H^2(\mathbb R)$.
		
		Then we prove the lemma in the case $0<r<1$. Set
		\begin{align*}
			p=\frac1r>1,\qquad
			u=f^r,\qquad
			w=\omega^r,\qquad
			\delta=\varepsilon^r.
		\end{align*}
		Then we have
		\begin{align*}
			f_\varepsilon^r
			=
			\left(u^p+(\delta w)^p\right)^{1/p}
			=:U_\delta.
		\end{align*}
		Since $u\leq U_\delta\leq u+\delta w$,
		it concludes that $U_\delta\to u$ in $L^2(\mathbb R)$. Moreover, we have
		\begin{align*}
			(U_\delta)_y\to u_y
			\qquad\text{in }L^2(\mathbb R), \quad \text{as} \  \delta \to 0,
		\end{align*}
		while the second derivative can be decomposed as
		\begin{align*}
			(U_\delta)_{yy}
			=
			A_\delta u_{yy}
			+
			B_\delta\delta w_{yy}
			+
			R_\delta,
		\end{align*}
		where $0\leq A_\delta,B_\delta\leq1$,
		$A_\delta\to1$ on $\{u>0\}$, and
		\begin{align*}
			|R_\delta|
			\leq
			C_p\left(Q_u+\delta Q_w\right),
			\qquad
			R_\delta\to0
			\quad\text{a.e.}, \quad \text{as} \  \delta \to 0.
		\end{align*}
		Here the identities may be justified by a standard positive
		regularization. Since $u_y=u_{yy}=0$ a.e. on $\{u=0\}$, the dominated
		convergence theorem together with
		\eqref{power approximation quotient} gives
		\begin{align*}
			(U_\delta)_{yy}\to u_{yy}
			\qquad\text{in }L^2(\mathbb R), \quad \text{as} \  \delta \to 0.
		\end{align*}
		Consequently,
		\begin{align*}
			U_\delta\to u
			\qquad\text{in }H^2(\mathbb R), \quad \text{as} \  \delta \to 0.
		\end{align*}
		Recalling that $U_\delta=f_\varepsilon^r$, $u=f^r$, and
		$\delta=\varepsilon^r$, we obtain \eqref{power approximation H2}. This completes the proof.
		
	\end{proof}

	\section{Local and global well-posedness: without vacuum}
	
	\indent In this section, we establish the global well-posedness in the absence of vacuum, which lays the foundation for proving the corresponding result in $\mathbb{R}$ in the presence of vacuum in the next section. We begin with the following local existence result.
	
	\begin{lemma}\label{local thm bdd}
		Let $I=(\alpha_0,\beta_0)\subset\mathbb{R}$, $\gamma>1$, and $\beta>0$. Let $\varrho_0$ be a given reference density and  the initial data  $(J_0,v_0)$ satisfy
		\begin{align}\label{local initial data bdd}
			\begin{cases}
				&0<\underline{\varrho}\leq \varrho_0\leq \overline{\varrho}
				\quad\text{in }I,\qquad
				\varrho_0\in H^2(I),\qquad
				\varrho_0^\beta,\ \varrho_0^\gamma\in H^2(I),\\
				&0<\underline{J}\leq J_0\leq \overline{J}
				\quad\text{in }I,\qquad
				J_0\in H^2(I),\qquad
				v_0\in H^2(I).
			\end{cases}
		\end{align}
		Set $\varrho_{0,*}:=\frac{\varrho_0}{J_0},$
		which represents the initial density corresponding to $J_0$.
		The initial effective viscous flux is given by
		\begin{align}\label{initial effective flux general J}
			G_0
			:=
			\frac{\mu(\varrho_{0,*})}{J_0}v_{0y}
			-\varrho_{0,*}^{\gamma}.
		\end{align}
		Assume that
		\begin{align}\label{local compatibility general J}
			G_0|_{\partial I}=0,
			\qquad
			(G_0)_y=\sqrt{\varrho_{0}} g
		\end{align}
		for some $g\in L^2(I)$.
		
		Then there exists a positive time $T_0$, depending only on
		$\gamma$, $\beta$, $\underline{\varrho}$, $\overline{\varrho}$, $\underline{J}$, $\overline{J}$,
		$\|\varrho_0\|_{H^2(I)}$, $\|\varrho_0^\beta\|_{H^2(I)}$, $\|\varrho_0^\gamma\|_{H^2(I)}$,
		$\|J_0\|_{H^2(I)}$, $\|v_0\|_{H^2(I)}$,
		$\|g\|_{L^2(I)}$,
		such that system \eqref{eq2}, subject to
		\begin{align}\label{bdd boundary data general}
			(J,v)|_{t=0}=(J_0,v_0),
			\qquad
			G|_{\partial I}=0,
		\end{align}
		has a unique strong solution $(J,v)$ in $I\times(0,T_0)$ satisfying
		\begin{align}\label{local regularity bdd}
			\begin{cases}
				&\frac{\underline{J}}{2}\leq J(y,t)\leq 2\overline{J},
				\qquad
				(y,t)\in I\times[0,T_0],\\
				&J-J_0\in C([0,T_0];H^2(I)),
				\qquad
				J_t\in C([0,T_0];H^1(I))
				\cap L^2(0,T_0;H^2(I)),\\
				&v\in C([0,T_0];H^2(I))
				\cap L^2(0,T_0;H^3(I)),
				\qquad
				v_t\in L^2(0,T_0;H^1(I)).
			\end{cases}
		\end{align}
	\end{lemma}
	\begin{proof}
		The proof follows by the standard iteration argument for uniformly parabolic systems, with only minor modifications of the argument in \cite{Li2020Nonheat} and we therefore omit the details.
	\end{proof}
	
	\begin{remark}
		For the original problem considered in this paper, one has
		$J_0\equiv1$. The general initial deformation $J_0$ in
		Proposition \ref{local thm bdd} is introduced only to allow the
		system to be restarted from a positive time in the continuation argument.
	\end{remark}
	
	\begin{remark}
		We impose the stress-free boundary condition $	G|_{\partial I}=0$ on the auxiliary bounded-domain problem. Indeed, defining $\xi(y,t):=\int_{\alpha_0}^{y}\varrho_0 v dz$
		and recalling that $G_y=\varrho_0v_t$, we have $\xi_t=G-G(\alpha_0,t)=G$.
		This identity plays an important role in deriving pointwise bounds for $J$
		and, consequently, for $\varrho$.
		Moreover, since $G(\alpha_0,t)=0$, it yields
		\begin{align}\label{remark:G estimate }
			|G(y,t)|^2
			=2\int_{\alpha_0}^{y}GG_y\,dz
			\leq
			2\|G\|_{L^2(I)}\|G_y\|_{L^2(I)},
		\end{align}
		and hence
		\begin{align}\label{remark:G Linfty estimate}
			\|G\|_{L^\infty(I)}^2
			\leq
			2\|G\|_{L^2(I)}\|G_y\|_{L^2(I)}.
		\end{align}
		In particular, the constant in this estimate is independent of the length of $I$.
		The above consequences use only the boundary condition at
		$y=\alpha_0$. Nevertheless, throughout the bounded-domain problem we
		impose the full condition $G|_{\partial I}=0$ at both endpoints, which is
		also used to eliminate boundary terms in the subsequent energy estimates.
	\end{remark}
	
	\begin{remark}
		If the boundary condition $G|_{\partial I}=0$ in \eqref{bdd boundary data general} is replaced by $v|_{\partial I}=0$, the results can be proved similarly by using the method in \cite{Li2020Nonheat}.
	\end{remark}
	
	Throughout the remainder of this section, we assume that $(J,v)$ is a strong solution to the system \eqref{eq2}, subject to the initial and boundary conditions
	\begin{align}\label{bdd boundary condition}
		(J,v)|_{t=0}=(1,v_0),
		\qquad
		G|_{\partial I}=0.
	\end{align}
	We also assume that $(J,v)$ satisfies the regularity stated in Proposition
	\ref{local thm bdd}, with $T_0$ therein replaced by a positive
	time $T$. We shall derive a series of a priori estimates for $(J,v)$ that are independent of the lower bound of the density as well as of $\alpha_0$ and $\beta_0$.
	
	Throughout this paper, $C$ will denote a generic positive constant independent of the lower bound of the density as well as $\alpha_0$ and $\beta_0$, which may vary from line to line. Since inequality \eqref{GN bounded interval uniform} in Lemma 2.1 will be used repeatedly later, we always assume that $\beta_0 - \alpha_0  \geq 1$ in the rest of this section.
	
	The following is the basic energy estimate.
	\begin{lemma}\label{prop basic energy estimate}
		It holds that
		\begin{align}
			&\sup_{0 \leq t \leq T} \int_{I} \left( \frac{1}{2} \varrho_0 v^2 + \frac{1}{\gamma-1} \varrho^{\gamma}_0 J^{1-\gamma} \right) dy + \int_0^T \int_{I} \mu(\varrho) \frac{v^2_y}{J} dydt \leq 2E_0,
		\end{align}
		where $E_0= \frac{1}{2}\int_{\alpha_0}^{\beta_0} \varrho_0 v^2_0 dy + \frac{1}{\gamma-1} \int_{\alpha_0}^{\beta_0} \varrho^{\gamma}_0 J^{1-\gamma}_0 dy$.
	\end{lemma}
	
	Lower bound for $J$ and upper bound for $\varrho$ are crucial for our further proof, which are as follows.
	\begin{lemma}\label{prop varrho upper bound}
		It holds that
		\begin{align}
			\varrho(y,t) \leq C, \quad (y,t) \in I \times (0,T)
		\end{align}
		and
		\begin{align}\label{J low bound}
			J(y,t) \geq \underline{C}, \quad (y,t) \in I \times (0,T),
		\end{align}
		where $C$ and $\underline{C}$ are positive constants depending only on $\beta$, $\| \varrho_0 \|_{L^1(I)}$, $\| \varrho_0 \|_{H^1(I)}$ and $E_0$.
	\end{lemma}
	\begin{proof}
		Let $\xi = \int_{\alpha_0}^{y} \varrho_0 v dz.$ Using $\eqref{eq3}_2$, we can get that
		\begin{align}\label{xi yt eq}
			(\xi)_{yt} = G_y.
		\end{align}
		From \eqref{eq3}$_1$, we have $ J \varrho_t + \varrho v_y = 0 $.
		Using \eqref{effective flux}, \eqref{bdd boundary condition} and integrating \eqref{xi yt eq} with respect to $y$ over $(\alpha_0, y)$ yield
		\begin{align}\label{xi eq}
			\xi_t + \left( \frac{\mu(\varrho) \varrho_t}{\varrho} \right) + \varrho^{\gamma} = 0.
		\end{align}
		Denote
		\begin{align}\label{eta denotation}
			\eta(\varrho) = \int_{1}^{\varrho} \frac{\mu(s)}{s} \, ds =
			\log \varrho + \frac{1}{\beta}\bigl(\varrho^\beta - 1\bigr).
		\end{align}
		It follows from \eqref{xi eq} that
		\begin{align}\label{xi eq2}
			(\xi + \eta(\varrho))_t (y,t) + \varrho^{\gamma}(y,t) = 0.
		\end{align}
		Integrating \eqref{xi eq2} over $(0,t)$, we have
		\begin{align*}
			\xi(y,t)-\xi(y,0) + \eta(\varrho)(y,t)-\eta(\varrho_0)(y) + \int_0^t \varrho^{\gamma}(y,s) ds = 0.
		\end{align*}
		Since
		\begin{align}\label{xi estimate}
			|\xi(y,t)| &= |\int_{\alpha_0}^{y} \varrho_0 v(z,t) dz|
			\leq \int_{\alpha_0}^{\beta_0} | \varrho_0 v | dy
			\leq \|\sqrt{\varrho_0} v\|_{L^2(I)} \|\varrho_0\|_{L^1(I)}^{1/2} \leq C,
		\end{align}
		we have
		\begin{align*}
			\eta(\varrho) - \eta(\varrho_0) = \log \frac{\varrho}{\varrho_0} + \frac{\varrho^{\beta}_0}{\beta}\left(  (\frac{\varrho}{\varrho_0})^{\beta} -1 \right) \leq C,
		\end{align*}
		which implies that
		\begin{align}\label{J low bound in lemma}
			\frac{1}{J} = \frac{\varrho}{\varrho_0} \leq C ,\quad J \geq \underline{C}>0.
		\end{align}
		Moreover, by Lemma \ref{lemma GN bounded interval}, we get
		$\| \varrho_0 \|_{L^{\infty}(I)} \leq C \left( \|\varrho_0\|_{L^2(I)} + \|\varrho_0\|^{\frac{1}{2}}_{L^2(I)} \|\varrho'_0\|^{\frac{1}{2}}_{L^2(I)} \right) \leq C$.
		This, together with \eqref{J low bound in lemma} and the fact $J\varrho = \varrho_0$, yields
		\begin{align}
			\varrho \leq C.
		\end{align}
		The proof of Lemma \ref{prop varrho upper bound} is finished.
	\end{proof}
	
	An a priori upper bound for $J$ is stated as
	
	\begin{lemma}\label{prop J upper bound}
		It holds that
		\begin{align}\label{J upper bound}
			J(y,t) \leq C, \quad (y,t) \in I \times (0,T),
		\end{align}
		where $C$ is a positive constant depending only on $\gamma$, $\beta$, $\| \varrho_0 \|_{L^1(I)}$, $\| \varrho_0 \|_{H^1(I)}$, $T$ and $E_0$.
	\end{lemma}
	\begin{proof}
		Let $\zeta(y,t) = \log J - \frac{1}{\beta} \varrho^{\beta}$. Direct calculation gives that
		\begin{align*}
			\zeta_t = (\log J)_t + \varrho^{\beta}\frac{v_y}{J} = \frac{v_y}{J} + \varrho^{\beta}\frac{v_y}{J} = \mu(\varrho)\frac{v_y}{J}.
		\end{align*}
		By $G = \mu(\varrho) \frac{v_y}{J} - \varrho^{\gamma}$, we obtain that
		\begin{align*}
			\zeta_t = G + \varrho^{\gamma}.
		\end{align*}
		It follows from \eqref{xi eq} that
		\begin{align}\label{xi-zeta eq}
			(\xi - \zeta)_t + \varrho^{\gamma} = 0.
		\end{align}
		Integrating \eqref{xi-zeta eq} over $(0,t)$, one obtain that
		\begin{align}\label{upper bound of zeta}
			\zeta = \xi - \xi_0 + \zeta_0 + \int_0^t \varrho^{\gamma} ds \leq C,
		\end{align}
		where we used the fact \eqref{xi estimate} and
		$\zeta_0 = \log J_0 - \frac{1}{\beta} \varrho^{\beta}_0 \leq - \frac{1}{\beta} \varrho^{\beta}_0 \leq 0.$
		Thus, Proposition \ref{prop varrho upper bound}, together with \eqref{upper bound of zeta}, yields
		\begin{align}
			J \leq C.
		\end{align}
		The proof of Lemma \ref{prop J upper bound} is finished.
	\end{proof}
	
	Now we are ready to obtain higher-order estimates of the solutions.
	
	\begin{lemma}\label{prop v-y L-infty}
		It holds that
		\begin{align}\label{vy Linfty L2}
			\sup_{0 \leq t \leq T} \int_{I} v^2_y dy + \int_0^T \int_{I} \varrho_0 v^2_t dy ds \leq C,
		\end{align}
		where $C$ is a positive constant depending only on $\gamma$, $\beta$, $\|v_{0y}\|_{L^2(I)}$, $\| \varrho_0 \|_{L^1(I)}$, $\| \varrho_0 \|_{H^1(I)}$, $E_0$ and $T$.
	\end{lemma}
	\begin{proof}
		Multiplying equation $\eqref{eq3}_2$ by $v_t$, integrating over $I$, and using
		integration by parts together with \eqref{bdd boundary condition}, we obtain
		\begin{align}\label{eq:vy2}
			&\frac{1}{2} \frac{d}{dt} \int_{I} \frac{\mu(\varrho)}{J} v^2_y dy + \int_{I} \varrho_0 v^2_t dy \nonumber\\
			&= \frac{d}{dt} \int_{I} \varrho^{\gamma} v_y dy - \int_{I} (\varrho^{\gamma})_t v_y dy - \frac{1}{2} \int_{I} \frac{\mu(\varrho)}{J^2} v^3_y dy + \frac{1}{2} \int_{I} \frac{v^2_y}{J} (\mu(\varrho))_t dy.
		\end{align}
		Combining \eqref{eq:vy2} with Lemma \ref{prop varrho upper bound} and Lemma \ref{prop J upper bound} and using Young inequality, we have
		\begin{align}
			\frac{1}{2}&\frac{d}{dt} \int_{I} \frac{\mu(\varrho)}{J} v^2_y dy + \int_{I} \varrho_0 v^2_t dy \nonumber\\
			&\leq \frac{d}{dt} \int_{I} \varrho^{\gamma} v_y dy + C \| v_y \|^2_{L^2(I)} + C \| v_y \|^2_{L^2(I)} \| v_y \|_{L^{\infty}(I)}\nonumber\\
			&\leq \frac{d}{dt} \int_{I} \varrho^{\gamma} v_y dy + C (1 + \| v_y \|^2_{L^2(I)}) \| v_y \|^2_{L^2(I)} + \epsilon \| \sqrt{\varrho_0} v_t \|^2_{L^2(I)} + C,
		\end{align}
		where we used the fact that
		\begin{align*}
			\| v_y \|_{L^{\infty}(I)} &= \| \frac{J}{\mu(\varrho)} (G + \pi) \|_{L^{\infty}(I)}\\
			&\leq C\| G \|^{\frac{1}{2}}_{L^2(I)} \| G_y \|^{\frac{1}{2}}_{L^2(I)} + C\\
			&\leq C ( \| \frac{\mu(\varrho) v_y}{J} \|_{L^2(I)} + 1 )^{\frac{1}{2}} \| \sqrt{\varrho_0} v_t \|^{\frac{1}{2}}_{L^2(I)} + C.
		\end{align*}
		Taking $\epsilon>0$ sufficiently small, the term $\epsilon \| \sqrt{\varrho_0} v_t \|^2_{L^2(I)}$
		can be absorbed into the left-hand side. Then integrating the above equation with respect to $t$ over $(0,t)$ and using the fact that
		$ \frac{\mu(\varrho)}{J} \geq \frac{1}{J} \geq \frac{1}{C}:=c_0 >0$
		yields
		\begin{align}
			&\frac{1}{2}\| v_y \|^2_{L^2(I)} + \int_0^t \| \sqrt{\varrho_0} v_t \|^2_{L^2(I)} ds \nonumber\\
			&\leq C \int_{I} \varrho^{\gamma} v_y dy + C \int_0^t (1 + \| v_y \|^2_{L^2(I)}) \| v_y \|^2_{L^2(I)} ds + C \nonumber\\
			&\leq C \| \varrho^{\gamma} \|_{L^2(I)} \| v_y \|_{L^2(I)} + C \int_0^t (1 + \| v_y \|^2_{L^2(I)}) \| v_y \|^2_{L^2(I)} ds + C \nonumber\\
			&\leq \epsilon \| v_y \|^2_{L^2(I)} + C \int_0^t (1 + \| v_y \|^2_{L^2(I)}) \| v_y \|^2_{L^2(I)} ds + C  .
		\end{align}
		Choosing $\epsilon>0$ sufficiently small and applying
		Proposition \ref{prop basic energy estimate} and Gronwall inequality,
		we obtain
		\begin{align}
			\sup_{0 \leq t \leq T} \int_{I} v^2_y dy + \int_0^T \int_{I} \varrho_0 v^2_t dy ds \leq C.
		\end{align}
		Thus, the proof of Lemma \ref{prop v-y L-infty} is completed.
	\end{proof}
	
	Based on Lemma \ref{prop v-y L-infty}, we have
	\begin{coro}
		It holds that
		\begin{align}\label{G estimate}
			\sup_{0 \leq t \leq T} \int_{I} G^2 dy + \int_0^T \| \frac{G_y}{\sqrt{\varrho_0}} \|^2_{L^2(I)} ds + \int_0^T \| G \|^4_{L^4(I)} ds \leq C,
		\end{align}
		where $C$ is a positive constant depending only on $\gamma$, $\beta$, $\|v_{0y}\|_{L^2(I)}$, $\| \varrho_0 \|_{L^1(I)}$, $\| \varrho_0 \|_{H^1(I)}$, $E_0$ and $T$.
	\end{coro}
	\begin{proof}
		The conclusion follows directly from Lemma \ref{prop v-y L-infty}, $\eqref{eq3}_2$ and $$\| G \|^4_{L^4(I)} \leq \| G \|^2_{L^{\infty}(I)} \| G \|^2_{L^2(I)} \leq C\| G \|^3_{L^2(I)} \| G_y \|_{L^2(I)}.$$
	\end{proof}
	
	\begin{lemma}
		It holds that
		\begin{align}\label{Jy Linfty L2}
			\sup_{0 \leq t \leq T} \int_{I} J^2_y dy \leq C,		
		\end{align}
		where $C$ is a positive constant depending only on $\gamma$, $\beta$, $\|v_{0y}\|_{L^2(I)}$, $\| \varrho_0 \|_{L^1(I)}$, $\| \varrho_0 \|_{H^1(I)}$, $\| \varrho^{\gamma}_0 \|_{H^1(I)}$, $\| \varrho^{\beta}_0 \|_{H^1(I)}$, $E_0$ and $T$.
	\end{lemma}
	\begin{proof}
		Recalling that $v_y = \frac{J}{\mu(\varrho)}(G + \pi) $ and $J_t = v_y$, we obtain that
		\begin{align}
			J_t = \frac{J}{\mu(\varrho)}(G + \pi).
		\end{align}
		Differentiating the above equality with respect to $y$ and recalling that $\varrho = \frac{\varrho_0}{J}$ gives
		\begin{align}\label{J_yt formula}
			J_{yt} &= \left[ \frac{J}{\mu(\varrho)}(G + \pi) \right]_y \nonumber\\
			& = \frac{J_y}{\mu(\varrho)}(G + \pi) + \frac{J}{\mu(\varrho)}(G_y + \pi_y) - \frac{J(G+\pi)}{\mu(\varrho)^2} \left( \frac{(\varrho^{\beta}_0)_y}{J^{\beta}} - \beta \varrho^{\beta} \frac{J_y}{J} \right).
		\end{align}
		Multiplying \eqref{J_yt formula} by $J_y$ and integrating over $I$, we obtain
		\begin{align}
			\frac{1}{2} \frac{d}{dt} \int_{I} J^2_y dy &= \int_{I} \frac{G + \pi}{\mu(\varrho)} J^2_y dy + \int_{I} \frac{J J_y}{\mu(\varrho)} (G_y + \pi_y) dy\nonumber\\
			&- \int_{I} \frac{ J J_y (\varrho^{\beta}_0)_y (G + \pi)}{\mu(\varrho)^2 J^{\beta}} dy + \int_{I} \frac{\beta J^2_y \varrho^{\beta} (G + \pi)}{\mu(\varrho)^2} dy\nonumber\\
			&= \sum_{i=1}^{4} I_i.
		\end{align}
		We now estimate the terms $I_1, \ldots ,I_4$ separately.
		
		It follows from \eqref{remark:G Linfty estimate} and \eqref{G estimate} that
		\begin{align}\label{I1}
			|I_1| &= |\int_{I} \frac{G + \pi}{\mu(\varrho)} J^2_y dy| \nonumber\\
			&\leq C \| G + \pi \|_{L^{\infty}(I)} \| J_y \|^2_{L^2(I)} \nonumber\\
			&\leq C( \| G \|^{\frac{1}{2}}_{L^2(I)} \| G_y \|^{\frac{1}{2}}_{L^2(I)} + 1 ) \| J_y \|^2_{L^2(I)}\nonumber\\
			&\leq C( \| \sqrt{\varrho_0}v_t \|^2_{L^2(I)} + 1 ) \| J_y \|^2_{L^2(I)}.
		\end{align}
		The term $I_2$ is estimated as
		\begin{align}\label{I2}
			|I_2| &= |\int_{I} \frac{J J_y}{\mu(\varrho)} (G_y + \pi_y) dy| \nonumber\\
			&\leq C \| J_y \|_{L^2(I)} \| G_y \|_{L^2(I)} + C \| J_y \|_{L^2(I)} \| (\frac{\varrho_0}{J})^{\gamma}_y \|_{L^2(I)}\nonumber\\
			&\leq C \| J_y \|_{L^2(I)} \| \sqrt{\varrho_0} v_t \|_{L^2(I)} + C \| J_y \|_{L^2(I)} \left\{ \| \frac{(\varrho^{\gamma}_0)_y}{J^{\gamma}} \|_{L^2(I)} + \gamma \| \varrho^{\gamma}_0 \frac{J_y}{J^{\gamma+1}} \|_{L^2(I)} \right\}\nonumber\\
			&\leq C ( \| J_y \|^2_{L^2(I)} + \| \sqrt{\varrho_0} v_t \|^2_{L^2(I)} + 1 ).
		\end{align}
		For $I_3$, by \eqref{remark:G Linfty estimate} and \eqref{G estimate}, we have
		\begin{align}\label{I3}
			|I_3| &= |\int_{I} \frac{J J_y (\varrho^{\beta}_0)_y (G + \pi)}{\mu(\varrho)^2 J^{\beta}} dy|\nonumber\\
			&\leq C \| J_y \|_{L^2(I)} \| (\varrho^{\beta}_0)_y \|_{L^2(I)} ( \| G \|_{L^{\infty}(I)} + 1 )\nonumber\\
			&\leq C \left( \| G \|^{\frac{1}{2}}_{L^2(I)} \| G_y \|^{\frac{1}{2}}_{L^2(I)} + 1 \right) \| J_y \|_{L^2(I)} \nonumber\\
			&\leq C \| \sqrt{\varrho_0} v_t \|^{\frac{1}{2}}_{L^2(I)} \| J_y \|_{L^2(I)} + C\| J_y \|_{L^2(I)}\nonumber\\
			&\leq C ( \| \sqrt{\varrho_0} v_t \|_{L^2(I)} + 1 ) \| J_y \|_{L^2(I)}\nonumber\\
			&\leq C + C \| \sqrt{\varrho_0 } v_t \|^2_{L^2(I)} + C \| J_y \|^2_{L^2(I)}.
		\end{align}
		
		Finally, we estimate $I_4$. By \eqref{remark:G Linfty estimate} and \eqref{G estimate}, we have
		\begin{align}\label{I4}
			|I_4| &= |\int_{I} \frac{\beta J^2_y \varrho^{\beta} (G + \pi)}{\mu(\varrho)^2 } dy|\nonumber\\
			&\leq C \| J_y \|^2_{L^2(I)} \| G + \pi \|_{L^{\infty}(I)}\nonumber\\
			&\leq C \| J_y \|^2_{L^2(I)} \| G \|^{\frac{1}{2}}_{L^2(I)} \| G_y \|^{\frac{1}{2}}_{L^2(I)} + C\| J_y \|^2_{L^2(I)}\nonumber\\
			&\leq C \left( 1 + \| \sqrt{\varrho_0}v_t \|^2_{L^2(I)} \right) \| J_y \|^2_{L^2(I)}.
		\end{align}
		Combining \eqref{I1}-\eqref{I4}, we obtain
		\begin{align}
			\frac{1}{2}\frac{d}{dt} \int_{I} J^2_y dy \leq C(1 + \| \sqrt{\varrho_0}v_t \|^2_{L^2(I)}) (1 + \|J_y\|^2_{L^2(I)}).
		\end{align}
		Applying Lemma \ref{prop v-y L-infty} and Gronwall inequality yields the proof of the lemma.
	\end{proof}
	
	\begin{lemma}\label{prop varrho_0 v_t Linfity L2}
		It holds that
		\begin{align}\label{varrho_0 vt Linfty L2}
			\sup_{0 \leq t \leq T} \| \sqrt{\varrho_0} v_t \|_{L^2(I)} + \int_0^T \| v_{ty} \|^2_{L^2(I)} dt \leq C,
		\end{align}
		and
		\begin{align}\label{vyy Linfty L2}
			\sup_{0 \leq t \leq T} \left\{ \| G_y \|_{L^2(I)} + \| v_{yy} \|_{L^2(I)} \right\} \leq C ,
		\end{align}
		where $C$ is a positive constant depending only on $\gamma$, $\beta$, $\| g \|_{L^2(I)}$, $\|v_{0y}\|_{L^2(I)}$, $\| \varrho_0 \|_{L^1(I)}$, $\| \varrho_0 \|_{H^1(I)}$, $\| \varrho^{\gamma}_0 \|_{H^1(I)}$, $\| \varrho^{\beta}_0 \|_{H^1(I)}$, $E_0$ and $T$.
	\end{lemma}
	\begin{proof}
		First, differentiating $\eqref{eq3}_2$ with respect to $t$, multiplying the resulting equation by $v_t$, and integrating over $I$, we obtain, after integration by parts, that
		\begin{align*}
			&\frac{1}{2} \frac{d}{dt} \int_{I} \varrho_0 v^2_t dy
			+ \int_{I} \frac{\mu(\varrho)}{J} v^2_{ty} dy \nonumber\\
			&= \beta \int_{I} \varrho^{\beta} \frac{v_{ty} v^2_y}{J^2} dy
			+ \int_{I} \frac{\mu(\varrho)}{J^2} v^2_y v_{ty} dy
			- \gamma \int_{I} \varrho^{\gamma} \frac{v_y v_{ty}}{J} dy \nonumber\\
			&\leq C \| v_{ty} \|_{L^2(I)} \| v_{y} \|^2_{L^4(I)} + C\| v_{ty} \|_{L^2(I)} \| v_{y} \|_{L^2(I)}\nonumber\\
			&\leq \epsilon \| v_{ty} \|^2_{L^2(I)} + C \| v_{y} \|^4_{L^4(I)} + C \| v_{y} \|^2_{L^2(I)}\nonumber\\
			&\leq \epsilon \| v_{ty} \|^2_{L^2(I)} + C \| G \|^4_{L^4(I)} + C \| \pi \|^4_{L^4(I)} + C \| v_{y} \|^2_{L^2(I)}\nonumber\\
			&\leq \epsilon \| v_{ty} \|^2_{L^2(I)} + C \| G \|^4_{L^4(I)} + C \| \varrho_0 \|^{\gamma}_{L^{\gamma}(I)} + C \| v_{y} \|^2_{L^2(I)}\nonumber\\
			&\leq \epsilon \| v_{ty} \|^2_{L^2(I)} + C\| G \|^4_{L^4(I)} + C.
		\end{align*}
		Choosing $\epsilon>0$ sufficiently small and absorbing the corresponding term into the left-hand side, we obtain
		\begin{align*}
			&\frac{1}{2} \frac{d}{dt} \int_{I} \varrho_0 v^2_t dy + c \int_{I} v^2_{ty} dy \nonumber\\
			&\leq C\| G \|^4_{L^4(I)} + C,
		\end{align*}
		for some positive constant $c$.
		
		Integrating the above inequality over $(0,t)$, using the compatibility condition \eqref{compatibility condition lag}, and applying \eqref{G estimate} together with \eqref{remark:G Linfty estimate}, we get that
		\begin{align*}
			\frac{1}{2} \| \sqrt{\varrho_0} v_t \|^2_{L^2(I)} + \int_0^t \| v_{ty} \|^2_{L^2(I)} ds \leq \| \sqrt{\varrho_0} v_{t}(0) \|^2_{L^2(I)} + C \int_0^t \| G \|^4_{L^4(I)} ds + C \leq C,
		\end{align*}
		which implies that
		\begin{align}
			\sup_{0 \leq t \leq T} \| \sqrt{\varrho_0} v_t \|_{L^2(I)} + \int_0^T \| v_{ty} \|^2_{L^2(I)} dt \leq C.
		\end{align}
		
		Next, we estimate $G_y$ and $v_{yy}$. Recalling that $G_y=\varrho_0 v_t$,
		we have
		\begin{align}
			\|G_y\|_{L^2(I)} \leq \|\sqrt{\varrho_0}\|_{L^\infty(I)}
			\|\sqrt{\varrho_0}v_t\|_{L^2(I)} \leq C.
		\end{align}
		By \eqref{G estimate} and \eqref{remark:G Linfty estimate}, we obtain
		\begin{align}
			\sup_{0\leq t\leq T} \|G\|_{L^\infty(I)} \leq C.
		\end{align}
		Recalling that $v_y=\frac{J}{\mu(\varrho)}(G+\pi)$
		and using the uniform bounds of $J$, $\varrho$, and $\mu(\varrho)$, we have
		\begin{align}\label{vy Linfty estimate}
			\sup_{0\leq t\leq T} \|v_y\|_{L^\infty(I)} \leq C.
		\end{align}
		
		On the other hand, differentiating $G=\frac{\mu(\varrho)}{J}v_y-\pi$ with respect to $y$ gives
		\begin{align*}
			G_y = \frac{\mu(\varrho)}{J}v_{yy} + \left( \frac{\mu(\varrho)_y}{J} - \frac{\mu(\varrho)J_y}{J^2}
			\right)v_y - \pi_y,
		\end{align*}
		and
		\begin{align}\label{vyy formula}
			v_{yy} = \frac{J}{\mu(\varrho)}(G_y+\pi_y) - \frac{\mu(\varrho)_y}{\mu(\varrho)}v_y + \frac{J_y}{J}v_y.
		\end{align}
		
		Since
		\begin{align}
			\pi_y =
			\left(
			\frac{\varrho_0^\gamma}{J^\gamma}
			\right)_y
			=
			\frac{(\varrho_0^\gamma)_y}{J^\gamma}
			-
			\gamma
			\frac{\varrho_0^\gamma J_y}{J^{\gamma+1}},
		\end{align}
		it follows from the uniform bounds of $J$ and $\varrho$, together with the
		estimate of $J_y$, that
		\begin{align}
			\|\pi_y\|_{L^2(I)}
			\leq
			C\|(\varrho_0^\gamma)_y\|_{L^2(I)}
			+
			C\|J_y\|_{L^2(I)}
			\leq C.
		\end{align}
		Similarly, using
		\begin{align}\label{mu(varrho)_y formula}
			\mu(\varrho)_y = \left( 1+\frac{\varrho_0^\beta}{J^\beta}
			\right)_y = \frac{(\varrho_0^\beta)_y}{J^\beta} - \beta
			\frac{\varrho_0^\beta J_y}{J^{\beta+1}},
		\end{align}
		we have
		\begin{align}
			\|\mu(\varrho)_y\|_{L^2(I)}
			\leq
			C\|(\varrho_0^\beta)_y\|_{L^2(I)}
			+
			C\|J_y\|_{L^2(I)}
			\leq C.
		\end{align}
		Consequently, by \eqref{vy Linfty estimate} and \eqref{vyy formula},
		\begin{align}
			\|v_{yy}\|_{L^2(I)}
			&\leq
			C\|G_y\|_{L^2(I)}
			+
			C\|\pi_y\|_{L^2(I)}
			+
			C\|\mu(\varrho)_y\|_{L^2(I)}
			\|v_y\|_{L^\infty(I)} \nonumber\\
			&\quad
			+
			C\|J_y\|_{L^2(I)}
			\|v_y\|_{L^\infty(I)}
			\leq C,
		\end{align}
		which leads to
		\begin{align}
			\sup_{0\leq t\leq T}
			\|v_{yy}\|_{L^2(I)}
			\leq C.
		\end{align}
		The proof of Lemma \ref{prop varrho_0 v_t Linfity L2} is finished.
	\end{proof}
	
	\begin{lemma}\label{prop:Jyy Linfty L2}
		It holds that
		\begin{align}
			\sup_{0 \leq t \leq T} \| J_{yy} \|_{L^2(I)} + \int_{0}^T \| v_{yyy} \|^2_{L^2(I)} ds \leq C,
		\end{align}
		where $C$ is a positive constant depending only on $\gamma$, $\beta$, $K_0$, $\| g \|_{L^2(I)}$, $\|v_{0y}\|_{L^2(I)}$, $\| \varrho_0 \|_{L^1(I)}$, $\| \varrho_0 \|_{H^1(I)}$, $\| \varrho^{\gamma}_0 \|_{H^2(I)}$, $\| \varrho^{\beta}_0 \|_{H^2(I)}$, $E_0$ and $T$.
	\end{lemma}
	
	\begin{proof}
		Differentiating $\eqref{eq3}_2$ with respect to $y$, we obtain
		\begin{align}
			v_{yyy} &= \frac{J}{\mu(\varrho)} \left\{ \varrho'_0 v_t + \varrho_0 v_{ty} + \pi_{yy} - \mu(\varrho)_{yy} \frac{v_{y}}{J} - 2\mu(\varrho)_y \frac{v_{yy}}{J} + 2\mu(\varrho)_y \frac{v_y J_y}{J^2} \right\}\nonumber\\
			&+ \frac{J}{\mu(\varrho)} \left\{ 2 \mu(\varrho) \frac{v_{yy} J_y}{J^2} + \mu(\varrho) \frac{v_y J_{yy}}{J^2} - 2\mu(\varrho) \frac{v_y J^2_y}{J^3} \right\}.
		\end{align}
		Taking the $L^2(I)$-norm on both sides and using the uniform bounds for $J$ and $\mu(\varrho)$, we obtain
		\begin{align}
			\|v_{yyy}\|_{L^2(I)} & \lesssim \| \varrho'_0 v_t\|_{L^2(I)} + \| \varrho_0 v_{ty} \|_{L^2(I)} + \| \pi_{yy} \|_{L^2(I)} + \| \mu(\varrho)_{yy} \frac{v_{y}}{J} \|_{L^2(I)} + \| \mu(\varrho)_y \frac{v_{yy}}{J} \|_{L^2(I)} \nonumber\\
			&+ \| \mu(\varrho)_y \frac{v_y J_y}{J^2} \|_{L^2(I)}
			+ \| \mu(\varrho) \frac{v_{yy} J_y}{J^2} \|_{L^2(I)} + \| \mu(\varrho) \frac{v_y J_{yy}}{J^2} \|_{L^2(I)} + \| \mu(\varrho) \frac{v_y J^2_y}{J^3} \|_{L^2(I)} \nonumber\\
			&= \sum_{i=1}^{9} I_i.
		\end{align}
		
		Recalling \eqref{mu(varrho)_y formula}, we have
		\begin{align}
			\mu(\varrho)_{yy} = \frac{(\varrho^{\beta}_0)_{yy}}{J^{\beta}} - 2\beta \frac{(\varrho^{\beta}_0)_y J_y}{J^{\beta+1}} + \beta(\beta+1) \varrho^{\beta}_0 \frac{J^2_y}{J^{\beta+2}} - \beta \frac{\varrho^{\beta}_0 J_{yy}}{J^{\beta+1}}
		\end{align}
		and
		\begin{align}
			\pi_{yy} =
			\frac{(\varrho^{\gamma}_0)_{yy}}{J^{\gamma}} - 2\gamma \frac{(\varrho^{\gamma}_0)_y J_y}{J^{\gamma+1}} + \gamma(\gamma+1) \varrho^{\gamma}_0 \frac{J^2_y}{J^{\gamma+2}} - \gamma \frac{\varrho^{\gamma}_0 J_{yy}}{J^{\gamma+1}}.
		\end{align}
		We now estimate $I_1 - I_9$ separately.
		
		For $I_1$, we have
		\begin{align}
			I_1 = \| \varrho'_0 v_t \|_{L^2(I)} \leq C \| \sqrt{\varrho_0} v_t \|_{L^2(I)} \leq C,
		\end{align}
		where we used \eqref{decay condition} and \eqref{varrho_0 vt Linfty L2}.
		
		For $I_2$, we get
		\begin{align}
			I_2 \leq \| \varrho_0 v_{ty} \|_{L^2(I)} \leq C \| v_{ty} \|_{L^2(I)}.
		\end{align}
		
		For $I_3$, it follows from \eqref{thm initial data}, \eqref{GN bounded interval uniform} and \eqref{Jy Linfty L2}  that
		\begin{align}
			I_3 &\leq \| \pi_{yy} \|_{L^2(I)}\nonumber\\
			&\leq C \| (\varrho^{\gamma}_0)_{yy} \|_{L^2(I)} + C \| (\varrho^{\gamma}_0)_{y} J_y \|_{L^2(I)} + C \| J_{y} \|^2_{L^4(I)} + C \| J_{yy} \|_{L^2(I)}\nonumber\\
			&\leq C + C \| J_y \|_{L^{2}(I)} + C\| J_y \|^{\frac{3}{2}}_{L^2(I)} \| J_{yy} \|^{\frac{1}{2}}_{L^2(I)} + C \| J_y \|^2_{L^2(I)} + C \| J_{yy} \|_{L^{2}(I)}\nonumber\\
			&\leq C + C \| J_{yy} \|_{L^{2}(I)}.
		\end{align}
		
		For $I_4$, using \eqref{thm initial data}, \eqref{GN bounded interval uniform}, \eqref{Jy Linfty L2} and \eqref{vy Linfty estimate},
		we obtain
		\begin{align}
			I_4 &\leq \| \mu(\varrho)_{yy} \frac{v_{y}}{J} \|_{L^2(I)} \nonumber\\
			&\leq C \| (\varrho^{\beta}_0)_{yy} v_y \|_{L^{2}(I)} +C \| (\varrho^{\beta}_0)_y J_y v_y \|_{L^{2}(I)} + C \| J^2_{y} v_y \|_{L^{2}(I)} + C \| J_{yy} v_y \|_{L^{2}(I)}\nonumber\\
			&\leq C \| (\varrho^{\beta}_0)_{yy} \|_{L^{2}(I)} \| v_y \|_{L^{\infty}(I)} + C \| (\varrho^{\beta}_0)_{y} \|_{L^{\infty}(I)} \| v_{y} \|_{L^{\infty}(I)} \| J_{y} \|_{L^{2}(I)} \nonumber\\
			&+ C \| v_{y} \|_{L^{\infty}(I)} \| J_{y} \|^{\frac{3}{2}}_{L^{2}(I)} \| J_{yy} \|^{\frac{1}{2}}_{L^{2}(I)} + C \| v_{y} \|_{L^{\infty}(I)} \left( \| J_{yy} \|_{L^{2}(I)} + \|J_y\|^2_{L^2(I)}\right) \nonumber\\
			&\leq C + C \| J_{yy} \|_{L^{2}(I)}.
		\end{align}
		
		For $I_5$, by \eqref{GN bounded interval uniform}, \eqref{Jy Linfty L2}, \eqref{vyy Linfty L2} and
		\eqref{vy Linfty estimate},
		we obtain
		\begin{align}
			I_5 &\leq 2\| \mu(\varrho)_y \frac{v_{yy}}{J} \|_{L^2(I)}\nonumber\\
			& \leq C \| (\varrho^{\beta}_0)_{y} v_{yy} \|_{L^{2}(I)} + C \| J_{y} v_{yy} \|_{L^{2}(I)}\nonumber\\
			&\leq C + C \| J_y \|_{L^{\infty}(I)}\nonumber\\
			& \leq C + C \| J_{yy} \|_{L^2(I)}.
		\end{align}
		Similarly, we have
		\begin{align}
			&I_6 \leq 2\| \mu(\varrho)_y \frac{v_y J_y}{J^2} \|_{L^2(I)} \leq C + C \| J_{yy} \|_{L^2(I)},\nonumber\\
			&I_7 \leq 2 \| \mu(\varrho) \frac{v_{yy} J_y}{J^2} \|_{L^2(I)} \leq C + C \| J_{yy} \|_{L^2(I)},\nonumber\\
			&I_8 \leq \| \mu(\varrho) \frac{v_y J_{yy}}{J^2} \|_{L^2(I)} \leq C \| J_{yy} \|_{L^{2}(I)},\nonumber\\
			&I_9 \leq 2 \| \mu(\varrho) \frac{v_y J^2_y}{J^3} \|_{L^2(I)} \leq C + C\| J_{yy} \|_{L^{2}(I)}.
		\end{align}
		Combining the above estimates for $I_1$--$I_9$, we obtain
		\begin{align}\label{vyyy estimate}
			\|v_{yyy}\|_{L^2(I)}
			\leq C
			+C\|v_{ty}\|_{L^2(I)}
			+C\|J_{yy}\|_{L^2(I)}.
		\end{align}
		Recalling that $J_t = v_y$ and $J_0 = 1$, we have $J_{yy} = \int_0^t v_{yyy} ds$, which implies that
		\begin{align}
			\|J_{yy}\|_{L^2(I)} &\leq \|\int_0^t v_{yyy} ds\|_{L^2(I)}\nonumber\\
			&\leq C \int_0^t
			\left(
			\|v_{ty}\|_{L^2(I)}
			+
			\|J_{yy}\|_{L^2(I)}
			\right) ds + C\nonumber\\
			&\leq C t^{\frac{1}{2}} \left( \int_0^t \| v_{ty} \|^2_{L^2(I)} ds \right)^{\frac{1}{2}} +
			C \int_0^t
			\|J_{yy}\|_{L^2(I)}
			ds + C\nonumber\\
			&\leq C + C \int_0^t
			\|J_{yy}\|_{L^2(I)}
			ds.
		\end{align}
		Applying Gronwall inequality yields
		\begin{align}
			\sup_{0 \leq t \leq T} \|J_{yy}\|_{L^2(I)} \leq C.
		\end{align}
		The proof of the lemma is completed.
	\end{proof}
	
	As a consequence of Lemmas \ref{prop basic energy estimate}--\ref{prop:Jyy Linfty L2}, one has
	
	\begin{coro}\label{summary estimates bdd}
		Let $T>0$, and let $(J,v)$ be a strong solution to \eqref{eq2}
		in $I\times(0,T)$, subject to \eqref{bdd boundary condition}.
		Assume that \eqref{local initial data bdd} and \eqref{decay condition} holds, then it holds that
		\begin{align*}
			C^{-1}\leq J(y,t)\leq C,
			\qquad
			(y,t)\in I\times[0,T],
		\end{align*}
		\begin{align*}
			&\sup_{0\leq t\leq T}
			\Bigl(
			\|J-1\|_{H^2(I)}^2
			+\|J_t\|_{H^1(I)}^2
			+\|\sqrt{\varrho_0}v\|_{L^2(I)}^2
			+\|v_y\|_{H^1(I)}^2
			+\|\sqrt{\varrho_0}v_t\|_{L^2(I)}^2
			\Bigr)
			\nonumber\\
			&\quad
			+\int_0^T
			\Bigl(
			\|J_t\|_{H^2(I)}^2
			+\|v_{yt}\|_{L^2(I)}^2
			+\|v_y\|_{H^2(I)}^2
			\Bigr)\,dt
			\leq C,
		\end{align*}
		where $C$ depends only on
		$\gamma$, $\beta$, $K_0$, $\| g \|_{L^2(I)}$, $\|v_{0y}\|_{L^2(I)}$, $\| \varrho_0 \|_{L^1(I)}$, $\| \varrho_0 \|_{H^1(I)}$, $\| \varrho^{\gamma}_0 \|_{H^2(I)}$, $\| \varrho^{\beta}_0 \|_{H^2(I)}$, $E_0$ and $T$, but independent on $\underline{\varrho}$ and the length of $I$.
	\end{coro}
	
	We conclude this section with the following global well-posedness result
	in the absence of vacuum.
	
	\begin{theorem}\label{global thm bdd}
		Assume that the hypothesis of Lemma \ref{local thm bdd} hold
		with $J_0\equiv1$. Then for any $T>0$, the system \eqref{eq2}, subject to
		\eqref{bdd boundary condition}
		admits a unique global strong solution $(J,v)$ in
		$I\times(0,T)$, satisfying \eqref{local regularity bdd}.
	\end{theorem}
	
	\begin{proof}
		By Lemma \ref{local thm bdd}, there exists a unique local
		strong solution $(J,v)$ to system \eqref{eq2}, subject to \eqref{local initial data bdd} and \eqref{bdd boundary condition}. Assume that the solution can be extended to a maximal existence time $[0,T_{\max})$.
		We claim that $T_{\max}=\infty$, otherwise, if $T_{\max}<\infty$, by Corollary \ref{summary estimates bdd}, there exists a positive constant $C$, independent of $T \in (0,T_{\max})$, such that
		\begin{align*}
			C^{-1}\leq J(y,t)\leq C,
			\qquad
			(y,t)\in I\times[0,T],
		\end{align*}
		\begin{align*}
			&\sup_{0\leq t\leq T}
			\Bigl(
			\|J-1\|_{H^2(I)}^2
			+\|J_t\|_{H^1(I)}^2
			+\|\sqrt{\varrho_0}v\|_{L^2(I)}^2
			+\|v_y\|_{H^1(I)}^2
			+\|\sqrt{\varrho_0}v_t\|_{L^2(I)}^2
			\Bigr)
			\nonumber\\
			&\quad
			+\int_0^T
			\Bigl(
			\|J_t\|_{H^2(I)}^2
			+\|v_{yt}\|_{L^2(I)}^2
			+\|v_y\|_{H^2(I)}^2
			\Bigr)\,dt
			\leq C,
		\end{align*}
		Combining the above a priori estimates with the local existence result in Lemma \ref{local thm bdd}, the solution $(J,v)$ can be extended beyond $T_{\max}$. This contradicts the definition of $T_{\max}$ as the maximal existence time. Consequently, $T_{\max}=\infty$, which completes the proof of the theorem.
	\end{proof}

	\section{Global well-posedness: in the presence of vacuum}
	In this section, we prove the global well-posedness in the presence of vacuum.
	
	\textbf{Proof of Theorem 1.1.}
	
	\textbf{Existence.} \textit{Step 1. Approximations of the initial data.}
	
	In this step, we construct a sequence of non-vacuum initial data on expanding
	bounded intervals, compatible with the stress boundary condition.
	We first choose a sequence of expanding intervals. Set
	\begin{equation*}
		G_0
		:=
		(1+\varrho_0^\beta)v_{0y}
		-\varrho_0^\gamma,
		\qquad
		F_0
		:=
		\frac{G_0}{1+\varrho_0^\beta}
		=
		v_{0y}
		-
		\frac{\varrho_0^\gamma}{1+\varrho_0^\beta}.
	\end{equation*}
	It follows from \eqref{thm initial data} that
	$G_0,F_0\in H^1(\mathbb R)$. Moreover, for any $R>0$,
	\begin{equation*}
		\int_0^R F_0(y)\,dy
		=
		v_0(R)-v_0(0)
		-
		\int_0^R
		\frac{\varrho_0^\gamma}{1+\varrho_0^\beta}\,dy.
	\end{equation*}
	By \eqref{thm initial data} and \eqref{v_0 far field condition}, the integrals
	\begin{equation*}
		\int_0^{+\infty} F_0(y)\,dy,
		\qquad
		\int_{-\infty}^0F_0(y)\,dy
	\end{equation*}
	are finite.
	
	Consequently, there exist two sequences
	$\{\alpha_n\}_{n=1}^\infty$ and
	$\{\beta_n\}_{n=1}^\infty$ such that
	\begin{equation*}
		\lim_{n\to\infty}\alpha_n=-\infty,
		\qquad
		\lim_{n\to\infty}\beta_n=+\infty,
	\end{equation*}
	and
	\begin{equation*}
		\lim_{n\to\infty}
		\left(
		|\alpha_n||F_0(\alpha_n)|
		+
		\beta_n|F_0(\beta_n)|
		\right)
		=0.
	\end{equation*}
	
	Since $\varrho_0^\beta\in H^2(\mathbb R)\hookrightarrow
	L^\infty(\mathbb R)$ and
	$G_0=(1+\varrho_0^\beta)F_0$, we obtain
	\begin{align}\label{endpoint selection G0}
		\lim_{n\to\infty}
		\left(
		|\alpha_n||G_0(\alpha_n)|
		+
		\beta_n|G_0(\beta_n)|
		\right)
		=0.
	\end{align}
	In particular,
	$$
	\lim_{n\to\infty}G_0(\alpha_n)
	=
	\lim_{n\to\infty}G_0(\beta_n)
	=0.
	$$
	Passing to subsequences if necessary, we may assume that
	$I_n:=(\alpha_n,\beta_n)$ is increasing and
	$I_n\uparrow\mathbb R$.
	
	Since $\varrho_0\not\equiv0$ and
	$\varrho_0\in H^2(\mathbb R)\hookrightarrow C^1(\mathbb R)$,
	there exist a bounded interval $K_*=[y_-,y_+]$ and a constant
	$\kappa_*>0$ such that
	$
	\varrho_0(y)\geq2\kappa_*,
	\   y\in K_*.
	$
	Discarding finitely many terms if necessary, we may assume that
	$K_*\subset I_n$ for all $n$. Choose a fixed function
	$\eta\in C^\infty(\mathbb R)$ satisfying
	$$
	0\leq\eta\leq1,\qquad
	\eta(y)=0\quad\text{for }y\leq y_-,
	\qquad
	\eta(y)=1\quad\text{for }y\geq y_+.
	$$
	Thus,
	$
	\operatorname{supp}\eta_y\subset K_*.
	$
	
	We next construct a strictly positive approximation of the initial
	density. Define
	$$
	\omega_n(y):=\frac{1}{n}e^{-y^2},
	$$
	and set
	\begin{align}\label{rho0n definition}
		\varrho_{0n}
		:=
		(\varrho_0+\omega_n)|_{I_n}.
	\end{align}
	Then
	$
	\inf_{I_n}\varrho_{0n}>0
	$
	for every $n$. Moreover, applying Lemma
	\ref{lem power approximation} with
	$\omega(y)=e^{-y^2}$ and $\varepsilon=\frac 1 n$, we have
	\begin{align}\label{rho0n convergence}
		&\|\varrho_{0n}-\varrho_0\|_{L^1(I_n)}
		+
		\|\varrho_{0n}-\varrho_0\|_{H^2(I_n)}
		\longrightarrow0, \quad \text{as}\   n \to \infty,
		\nonumber\\
		&\|\varrho_{0n}^\beta-\varrho_0^\beta\|_{H^2(I_n)}
		+
		\|\varrho_{0n}^\gamma-\varrho_0^\gamma\|_{H^2(I_n)}
		\longrightarrow0, \quad \text{as}\   n \to \infty.
	\end{align}
	Consequently,
	\begin{equation}\label{eq:varrho_0n-H2-bound}
		\sup_n
		\Big(
		\|\varrho_{0n}\|_{L^1(I_n)}
		+
		\|\varrho_{0n}\|_{H^2(I_n)}
		+
		\|\varrho_{0n}^\beta\|_{H^2(I_n)}
		+
		\|\varrho_{0n}^\gamma\|_{H^2(I_n)}
		\Big)
		\leq C.
	\end{equation}
	
	Furthermore,
	$
	|(\omega_n)_y|
	=
	\frac{2|y|}{n}e^{-y^2}
	\leq
	C\sqrt{\omega_n},
	$
	where $C$ is independent of $n$. Hence, by \eqref{decay condition},
	\begin{equation*}
		|(\varrho_{0n})_y|
		\leq
		|\varrho_{0y}|+|(\omega_n)_y|
		\leq
		K_0\sqrt{\varrho_0}
		+
		C\sqrt{\omega_n}
		\leq
		C(K_0+1)\sqrt{\varrho_{0n}}, \quad y\in I_n.
	\end{equation*}
	
	We next modify the initial effective viscous flux in order to satisfy
	the stress boundary condition. Define
	\begin{align}\label{qn G0n definition}
		q_n(y)
		&:=
		(1-\eta(y))G_0(\alpha_n)
		+
		\eta(y)G_0(\beta_n),
		\nonumber\\
		G_{0n}
		&:=G_0-q_n,
		\qquad y\in I_n.
	\end{align}
	Then it yields
	$$
	G_{0n}(\alpha_n)
	=
	G_{0n}(\beta_n)
	=0.
	$$
	
	We now show that the above modification $q_n(y)$ tends to zero. By
	\eqref{endpoint selection G0},
	\begin{align*}
		\|q_n\|_{L^2(I_n)}^2
		\leq
		C(1+|\alpha_n|)|G_0(\alpha_n)|^2
		+
		C(1+\beta_n)|G_0(\beta_n)|^2
		\longrightarrow0, \quad \text{as}\   n \to \infty.
	\end{align*}
	Moreover,
	\begin{align*}
		\|q_n\|_{L^1(I_n)}
		\leq C\Big(
		|\alpha_n||G_0(\alpha_n)|
		+\beta_n|G_0(\beta_n)|
		+
		|G_0(\alpha_n)|
		+
		|G_0(\beta_n)|
		\Big)
		\longrightarrow0, \quad \text{as}\   n \to \infty.
	\end{align*}
	Since
	$
	(q_n)_y
	=
	\bigl(
	G_0(\beta_n)-G_0(\alpha_n)
	\bigr)\eta_y,
	$
	we obtain
	\begin{align}\label{qn convergence approximation}
		\|q_n\|_{H^1(I_n)}
		+
		\|q_n\|_{L^1(I_n)}
		\longrightarrow0, \quad \text{as}\   n \to \infty.
	\end{align}
	Consequently,
	\begin{align}\label{G0n-H1-bound}
		\|G_{0n}-G_0\|_{H^1(I_n)}
		\longrightarrow0, \   \text{as} \  n \to \infty,
		\qquad
		\sup_n\|G_{0n}\|_{H^1(I_n)}
		\leq C.
	\end{align}
	
	We now construct the approximate initial velocity. Fix
	$y_*\in(y_-,y_+)$ and define
	\begin{align}\label{v0n definition}
		v_{0n}(y)
		:=
		v_0(y_*)
		+
		\int_{y_*}^y
		\frac{G_{0n}(z)+\varrho_{0n}^\gamma(z)}{1+\varrho_{0n}^\beta(z)}dz,
		\qquad y\in I_n.
	\end{align}
	Then we have
	$$
	(v_{0n})_y
	=
	\frac{G_{0n}+\varrho_{0n}^\gamma}{1+\varrho_{0n}^\beta}.
	$$
	Hence
	$$
	G_{0n}
	=
	(1+\varrho_{0n}^\beta)(v_{0n})_y
	-\varrho_{0n}^\gamma.
	$$
	Thus, $G_{0n}$ is exactly the initial effective viscous flux
	corresponding to $(\varrho_{0n},v_{0n})$.
	
	To verify the convergence of the velocity derivatives, we directly
	calculate
	\begin{align}\label{v0n derivative difference}
		(v_{0n})_y-v_{0y}
		&=
		\frac{G_{0n}-G_0}
		{1+\varrho_{0n}^\beta}
		+
		\frac{\varrho_{0n}^\gamma-\varrho_0^\gamma}
		{1+\varrho_{0n}^\beta}
		\nonumber\\
		&+
		(G_0+\varrho_0^\gamma)
		\left(
		\frac{1}{1+\varrho_{0n}^\beta}
		-
		\frac{1}{1+\varrho_0^\beta}
		\right), \  \text{as} \     n \to \infty.
	\end{align}
	Using
	$$
	\left|
	\frac{1}{1+a}
	-
	\frac{1}{1+b}
	\right|
	\leq |a-b|,
	\qquad a,b\geq0,
	$$
	together with \eqref{rho0n convergence} and
	\eqref{qn convergence approximation}, we obtain
	$$
	\begin{aligned}
		\|(v_{0n})_y-v_{0y}\|_{L^2(I_n)}
		&\leq
		C\|G_{0n}-G_0\|_{L^2(I_n)}
		+
		C\|\varrho_{0n}^\gamma-\varrho_0^\gamma\|_{L^2(I_n)}
		\\
		&+
		C\|\varrho_{0n}^\beta-\varrho_0^\beta\|_{L^2(I_n)}
		\longrightarrow0, \  \text{as} \     n \to \infty.
	\end{aligned}
	$$
	Differentiating \eqref{v0n derivative difference} with respect to
	$y$ and using the same argument together with \eqref{GN bounded interval uniform}, we further obtain
	\begin{align}\label{v0n derivative convergence}
		\|(v_{0n})_y-v_{0y}\|_{H^1(I_n)}
		\longrightarrow0, \  \text{as} \     n \to \infty.
	\end{align}
	In particular,
	\begin{equation}\label{v0ny-H1-bound}
		\sup_n\|(v_{0n})_y\|_{H^1(I_n)}
		\leq C,
	\end{equation}
	and hence $v_{0n}\in H^2(I_n)$ for every $n$.
	
	We also need to control the $L^{\infty}$ norm of the velocity. Since
	$v_{0n}(y_*)=v_0(y_*)$, it follows from
	\eqref{v0n derivative difference} that
	\begin{equation*}
		\|v_{0n}-v_0\|_{L^\infty(I_n)}
		\leq
		\|G_{0n}-G_0\|_{L^1(I_n)}
		+
		\|\varrho_{0n}^\gamma-\varrho_0^\gamma\|_{L^1(I_n)}
		+
		C\|\varrho_{0n}^\beta-\varrho_0^\beta\|_{L^2(I_n)}.
	\end{equation*}
	The first and the last terms tend to zero by \eqref{qn convergence approximation} and \eqref{rho0n convergence}.
	Moreover, since $\gamma>1$ and $\varrho_0$ is bounded,
	$$
	0\leq
	\varrho_{0n}^\gamma-\varrho_0^\gamma
	\leq
	C\omega_n
	\qquad\text{in }I_n.
	$$
	Hence,
	$$
	\|\varrho_{0n}^\gamma-\varrho_0^\gamma\|_{L^1(I_n)}
	\leq
	C\|\omega_n\|_{L^1(\mathbb R)}
	\longrightarrow0, \  \text{as} \quad n \to \infty.
	$$
	Therefore,
	\begin{align}\label{v0n Linfty convergence}
		\|v_{0n}-v_0\|_{L^\infty(I_n)}
		\longrightarrow0, \  \text{as} \quad n \to \infty.
	\end{align}
	
	It remains to verify the compatibility condition. Since only the
	product $\varrho_0g$ appears in \eqref{compatibility condition lag},
	we may take $g=0$ a.e. on $\{\varrho_0=0\}$. It follows from
	\eqref{qn G0n definition} and \eqref{compatibility condition lag} that
	$$
	(G_{0n})_y
	=
	\sqrt{\varrho_0}g
	+
	\bigl(
	G_0(\alpha_n)-G_0(\beta_n)
	\bigr)\eta_y.
	$$
	Define
	\begin{align}\label{gn definition}
		g_n
		:=
		\sqrt{\frac{\varrho_0}{\varrho_{0n}}}g
		+
		\bigl(
		G_0(\alpha_n)-G_0(\beta_n)
		\bigr)
		\frac{\eta_y}{\sqrt{\varrho_{0n}}},
		\qquad y\in I_n.
	\end{align}
	Then
	\begin{align}\label{approximate initial compatibility}
		G_{0n}|_{\partial I_n}=0,
		\qquad
		(G_{0n})_y=\sqrt{\varrho_{0n}} g_n.
	\end{align}
	Since $\varrho_{0n}\geq\varrho_0$, we have
	$
	0\leq
	\sqrt{\frac{\varrho_0}{\varrho_{0n}}}
	\leq1.
	$
	Moreover,
	$\operatorname{supp}\eta_y\subset K_*$ and
	$\varrho_{0n}\geq2\kappa_*$ on $K_*$. Hence
	\begin{equation}\label{gn-L2-bound}
		\|g_n\|_{L^2(I_n)}
		\leq
		\|g\|_{L^2(\mathbb R)}
		+
		C\left(
		|G_0(\alpha_n)|
		+
		|G_0(\beta_n)|
		\right)
		\leq C.
	\end{equation}
	Furthermore, by the dominated convergence theorem, we obtain
	$$
	\left\|
	\left(\sqrt{\frac{\varrho_0}{\varrho_{0n}}}-1\right)
	g
	\right\|_{L^2(I_n)}
	\longrightarrow0, \  \text{as} \quad n \to \infty
	$$
	and
	$$
	\left\|
	\bigl(
	G_0(\alpha_n)-G_0(\beta_n)
	\bigr)
	\frac{\eta_y}{\sqrt{\varrho_{0n}}}
	\right\|_{L^2(I_n)}
	\longrightarrow0, \  \text{as} \quad n \to \infty.
	$$
	Therefore,
	\begin{align}\label{gn convergence}
		\|g_n-g\|_{L^2(I_n)}
		\longrightarrow0, \  \text{as} \quad n \to \infty.
	\end{align}
	
	Finally, we verify the convergence of $\sqrt{\varrho_{0n}}v_{0n}$.
	Since $v_0 \in C_{loc}(\mathbb{R})$ and \eqref{v_0 far field condition} gives
	$v_0\in L^\infty(\mathbb R)$, we have
	$$
	\begin{aligned}
		&\left\|
		\sqrt{\varrho_{0n}}v_{0n}
		-
		\sqrt{\varrho_0}v_0
		\right\|_{L^2(I_n)}
		\\
		&\quad\leq
		\left\|
		\sqrt{\varrho_{0n}}(v_{0n}-v_0)
		\right\|_{L^2(I_n)}
		+
		\left\|
		(\sqrt{\varrho_{0n}}-\sqrt{\varrho_0})v_0
		\right\|_{L^2(I_n)}
		\\
		&\quad\leq
		\|\varrho_{0n}\|_{L^1(I_n)}^{1/2}
		\|v_{0n}-v_0\|_{L^\infty(I_n)}
		\\
		&\qquad
		+
		\|v_0\|_{L^\infty(\mathbb R)}
		\|\varrho_{0n}-\varrho_0\|_{L^1(I_n)}^{1/2}
		\longrightarrow0, \  \text{as} \quad n \to \infty,
	\end{aligned}
	$$
	where we used
	$$
	|\sqrt a-\sqrt b|^2\leq|a-b|,
	\qquad a,b\geq0.
	$$
	In particular, we have
	\begin{equation}\label{varrho0nv0n-L2-bound}
		\sup_n \|\sqrt{\varrho_{0n}}v_{0n}\|_{L^2(I_n)} \leq C.
	\end{equation}
	Collecting \eqref{eq:varrho_0n-H2-bound}, \eqref{G0n-H1-bound}, \eqref{v0ny-H1-bound}, \eqref{gn-L2-bound} and \eqref{varrho0nv0n-L2-bound}, we obtain
	\begin{align}\label{uniform approximate initial data}
		&\sup_n\Big(
		\|\varrho_{0n}\|_{L^1(I_n)}
		+
		\|\varrho_{0n}\|_{H^2(I_n)}
		+
		\|\varrho_{0n}^\beta\|_{H^2(I_n)}
		+
		\|\varrho_{0n}^\gamma\|_{H^2(I_n)}
		\nonumber\\
		&+
		\|\sqrt{\varrho_{0n}}v_{0n}\|_{L^2(I_n)}
		+
		\|(v_{0n})_y\|_{H^1(I_n)}
		+
		\|G_{0n}\|_{H^1(I_n)}
		+
		\|g_n\|_{L^2(I_n)}
		\Big)
		\leq C,
	\end{align}
	where $C$ is independent of $n$.
	Moreover,
	\begin{align}\label{approximate initial data convergence}
		&\|\varrho_{0n}-\varrho_0\|_{L^1(I_n)}
		+
		\|\varrho_{0n}-\varrho_0\|_{H^2(I_n)}
		+
		\|\varrho_{0n}^\beta-\varrho_0^\beta\|_{H^2(I_n)}
		+
		\|\varrho_{0n}^\gamma-\varrho_0^\gamma\|_{H^2(I_n)}
		\nonumber\\
		&+
		\|G_{0n}-G_0\|_{H^1(I_n)}
		+\|(v_{0n})_y-v_{0y}\|_{H^1(I_n)}
		+
		\left\|
		\sqrt{\varrho_{0n}}v_{0n}
		-
		\sqrt{\varrho_0}v_0
		\right\|_{L^2(I_n)}
		\nonumber\\
		&+
		\|g_n-g\|_{L^2(I_n)}
		\longrightarrow0,\  \text{as} \quad n \to \infty.
	\end{align}
	
	\textit{Step 2. Solutions to the system in $I_n \times (0,T)$ and a priori estimates.}
	
	For each positive integer $n$, let $(\varrho_{0n},v_{0n})$ be the approximate initial data constructed in Step 1. We consider system \eqref{eq2} on $I_n\times(0,T)$, subject to the initial and boundary conditions
	\begin{align}\label{approximation initial boundary condition}
		\varrho|_{t=0}
		=
		\varrho_{0n},
		\quad
		(J,v)|_{t=0}
		=
		(1,v_{0n}),
		\qquad
		G|_{y=\alpha_n,\beta_n}=0.
	\end{align}
	
	By \eqref{uniform approximate initial data} and
	\eqref{approximate initial data convergence}, the approximate initial
	data $(\varrho_{0n},v_{0n})$ satisfy all the assumptions of
	Theorem \ref{global thm bdd} for each fixed $n$. Hence, there exists
	a unique global strong solution $(J_n,v_n)$ to \eqref{eq2}, subject to
	\eqref{approximation initial boundary condition}. Moreover, applying Corollary
	\ref{summary estimates bdd} and using the uniform bounds in
	\eqref{uniform approximate initial data}, we obtain
	\begin{align}
		C^{-1}\leq J_n(y,t)\leq C,
		\qquad
		(y,t)\in I_n \times[0,T],
	\end{align}
	\begin{align}\label{proof thm1.1 collect estimate}
		&\sup_{0\leq t\leq T}
		\Bigl(
		\|J_n-1\|_{H^2(I_n)}^2
		+\|J_{nt}\|_{H^1(I_n)}^2
		+\|\sqrt{\varrho_{0n}}v_{n}\|_{L^2(I_n)}^2
		+\|v_{ny}\|_{H^1(I_n)}^2
		+\|\sqrt{\varrho_{0n}}v_{nt}\|_{L^2(I_n)}^2
		\Bigr)
		\nonumber\\
		&\quad
		+\int_0^T
		\Bigl(
		\|J_{nt}\|_{H^2(I_n)}^2
		+\|v_{nyt}\|_{L^2(I_n)}^2
		+\|v_{ny}\|_{H^2(I_n)}^2
		\Bigr)\,dt
		\leq C,
	\end{align}
	for any positive time $T$, where $C$ is independent of $n$.
	
	\textit{Step 3. Convergence and existence.}
	
	Let $k_0\in\mathbb N$ be sufficiently large such that
	$K_*\subset(-k_0,k_0)$. For any fixed $k\geq k_0$ and sufficiently
	large $n$, one has $(-k,k)\subset I_n$. Moreover, since
	$\varrho_{0n}\geq\varrho_0$ and	$\int_{K_*}\varrho_0\,dy>0$, using \eqref{poincare-type ineq} yields
	\begin{equation}\label{eq:f-L2loc-estimate}
		\|f\|_{L^2((-k,k))}
		\leq
		C_k\left(
		\|\sqrt{\varrho_{0n}}f\|_{L^2((-k,k))}
		+
		\|f_y\|_{L^2((-k,k))}
		\right),
	\end{equation}
	where $C_k$ is independent of $n$.
	
	Combining \eqref{eq:f-L2loc-estimate} with the uniform a priori estimates obtained
	in Step 2, we have
	\begin{align}\label{local uniform estimates}
		&\|J_n-1\|_{L^\infty(0,T;H^2((-k,k)))}
		+\|(J_n)_t\|_{L^\infty(0,T;H^1((-k,k)))}
		+\|\sqrt{\varrho_{0n}}v_n\|_{L^\infty(0,T;L^2((-k,k)))}
		\nonumber\\
		&\quad
		+\|v_n\|_{L^\infty(0,T;H^2((-k,k)))}
		+\|v_n\|_{L^2(0,T;H^3((-k,k)))}
		+\|(v_n)_t\|_{L^2(0,T;H^1((-k,k)))}
		\leq C_{k,T},
	\end{align}
	where $C_{k,T}$ is independent of $n$.
	
	By Cantor diagonal argument, there exist a subsequence,
	still denoted by $(J_n,v_n)$, and a pair $(J,v)$ such that, for every
	$k\geq k_0$,
	\begin{align}\label{eq:solution converge}
		\begin{cases}
			J_n-1\overset{*}{\rightharpoonup}J-1
			\quad\text{in }L^\infty(0,T;H^2((-k,k))), \quad \text{as}\quad n \to \infty,\\
			v_n\overset{*}{\rightharpoonup}v
			\quad\text{in }L^\infty(0,T;H^2((-k,k))), \quad \text{as}\quad n \to \infty,\\
			v_n\rightharpoonup v
			\quad\text{in }L^2(0,T;H^3((-k,k))), \quad \text{as}\quad n \to \infty, \\
			(J_n)_t\overset{*}{\rightharpoonup}J_t
			\quad\text{in }L^\infty(0,T;H^1((-k,k))), \quad \text{as}\quad n \to \infty, \\
			(v_n)_t\rightharpoonup v_t
			\quad\text{in }L^2(0,T;H^1((-k,k))), \quad \text{as}\quad n \to \infty.
		\end{cases}
	\end{align}
	
	Furthermore, by the Aubin--Lions lemma,
	\begin{align}\label{local strong convergence}
		(J_n,v_n)&\longrightarrow(J,v)
		\quad\text{in }C([0,T];H^1((-k,k))), \quad \text{as}\quad n \to \infty,\nonumber\\
		v_n&\longrightarrow v
		\quad\text{in }L^2(0,T;H^2((-k,k))), \quad \text{as}\quad n \to \infty.
	\end{align}
	
	On the other hand, by Step 1,
	\begin{equation*}
		\varrho_{0n}\longrightarrow\varrho_0,\qquad
		\varrho_{0n}^{\beta}\longrightarrow\varrho_0^\beta,\qquad
		\varrho_{0n}^{\gamma}\longrightarrow\varrho_0^\gamma
		\quad\text{in }H^2((-k,k)), \quad \text{as}\quad n \to \infty.
	\end{equation*}
	Hence, using \eqref{local strong convergence} and the uniform positive
	lower bound of $J_n$, we may pass to the limit in the equations
	satisfied by $(J_n,v_n)$ and obtain
	$$
	J_t=v_y,
	\qquad
	\varrho_0v_t
	+
	\left(\frac{\varrho_0^\gamma}{J^\gamma}\right)_y
	=
	\left(
	\frac{\mu(\varrho_0/J)}{J}v_y
	\right)_y
	$$
	in $(-k,k)\times(0,T)$. Since $k$ is arbitrary, $(J,v)$ satisfies
	\eqref{eq2} in $\mathbb R\times(0,T)$. Furthermore, by the weak lower semicontinuity of norms, all the uniform estimates in \eqref{proof thm1.1 collect estimate} pass to the limit, and hence the limit \((J,v)\) inherits the corresponding global bounds.
	
	Moreover, the convergence of the approximate initial data obtained in
	Step 1, together with \eqref{local strong convergence}, gives
	$$
	(J,v)|_{t=0}=(1,v_0).
	$$
	It remains to verify the time continuity required in the definition of strong
	solutions. By \eqref{eq:solution converge}, we have
	\begin{align*}
		J-1\in C([0,T];H^2(\mathbb R)),
		\qquad
		v_y\in C([0,T];H^1(\mathbb R)).
	\end{align*}
	Since $J_t=v_y$, it follows that
	$J_t\in C([0,T];H^1(\mathbb R))$. Moreover, since
	$\sqrt{\varrho_0}v_t\in L^\infty(0,T;L^2(\mathbb R))$, we obtain
	$\sqrt{\varrho_0}v\in C([0,T];L^2(\mathbb R))$. Recalling that
	$\varrho^{\beta} = (\frac{\varrho_0}{J})^\beta=\varrho_0^\beta J^{-\beta}$, the continuity of $J$
	and the uniform positive lower bound of $J$ further imply
	\begin{align*}
		\varrho^{\beta}_0, \  \varrho^{\gamma}_0
		\in C([0,T];H^2(\mathbb R)).
	\end{align*}
	
	Thus, $(J,v)$ is a global strong solution to \eqref{eq2} in
	$\mathbb R\times(0,T)$, subject to \eqref{initial lag}--\eqref{far field behavior lag}.
	
	\paragraph{Uniqueness.}
	Let $(J_1,v_1)$ and $(J_2,v_2)$ be two strong solutions to
	\eqref{eq2} with the same initial data. Denote
	$
	J:=J_1-J_2,
	$
	$
	v:=v_1-v_2,
	$
	and set
	$$
	a_i
	:=
	\frac{\mu(\varrho_0/J_i)}{J_i},
	\qquad
	\pi_i
	:=
	\frac{\varrho_0^\gamma}{J_i^\gamma},
	\qquad i=1,2.
	$$
	Then, straightforward calculations yield
	\begin{equation*}
		J_t=v_y,
	\end{equation*}
	and
	\begin{equation*}
		\varrho_0v_t
		-
		(a_1v_y)_y
		-
		\bigl((a_1-a_2)v_{2y}\bigr)_y
		+
		(\pi_1-\pi_2)_y
		=0.
	\end{equation*}
	Since $J_1$ and $J_2$ have uniform positive lower and upper bounds
	in $\mathbb R\times(0,T)$, we have
	\begin{equation*}
		a_1\geq c>0,
		\qquad
		|a_1-a_2|
		+
		|\pi_1-\pi_2|
		\leq C|J|.
	\end{equation*}
	Choosing a non-negative cutoff function $\chi \in C_0^{\infty}([-2,2])$ satisfying $\chi \equiv 1$ on $[-1,1]$ and set $\chi_R (y) = \chi(\frac{y}{R})$, for $R>0$. Multiplying the first equation by $J\chi^2_R$ and integrating over
	$\mathbb R$, we obtain, for any $\varepsilon>0$,
	\begin{equation}\label{eq:uniquenss-J}
		\frac12\frac{d}{dt}\|J\chi_R\|_{L^2}^2
		\leq
		\varepsilon\|v_y \chi_R\|_{L^2}^2
		+
		C_\varepsilon\|J \chi_R\|_{L^2}^2.
	\end{equation}
	Next multiplying the second equation by $\chi_R^2 v$ and integrating over $\mathbb{R}$ yield
	\begin{align}\label{eq:uniquenss-v}
		&\frac{1}{2}\frac{d}{dt} \int_{\mathbb{R}} \varrho_0 v^2 \chi^{2}_{R} dy
		+
		\int_{\mathbb{R}} a_1 v^2_y \chi^2_R dy \\
		&=
		-\int_{\mathbb{R}} (a_1 - a_2) v_{2y} v_y \chi^2_R dy
		+ \int_{\mathbb{R}} (\pi_1 - \pi_2) v_y \chi^2_R dy + 2\int_{\mathbb{R}} B v \chi_R \chi'_R dy,
	\end{align}
	where we denote $B= (\pi_1 - \pi_2) -a_1 v_y - (a_1-a_2) v_{2y} \in L^2(\mathbb{R} \times (0,T)) $.
	Hence, by Young inequality, we have
	\begin{align*}
		&\frac12\frac{d}{dt}
		\|\sqrt{\varrho_0}v \chi_R\|_{L^2}^2
		+
		c\|v_y \chi_R\|_{L^2}^2 \\
		&\leq
		\varepsilon\|v_y \chi_R\|_{L^2}^2
		+
		C_\varepsilon
		\left(
		1+\|v_{2y}\|_{L^\infty}^2
		\right)
		\|J \chi_R\|_{L^2}^2
		+ \| B \chi_R \|_{L^2} \| v \chi'_R \|_{L^2}.
	\end{align*}
	Combining \eqref{eq:uniquenss-J} and \eqref{eq:uniquenss-v} and choosing $\epsilon$ sufficiently small, we have
	\begin{align}\label{uniqueness energy inequality}
		&\frac{d}{dt}
		\left(
		\|J \chi_R\|_{L^2}^2
		+
		\|\sqrt{\varrho_0}v \chi_R\|_{L^2}^2
		\right)
		+
		c\|v_y \chi_R\|_{L^2}^2 \nonumber\\
		&\leq
		C\left(
		1+\|v_{2y} \|_{L^\infty}^2
		\right)
		\left(
		\|J \chi_R \|_{L^2}^2
		+
		\|\sqrt{\varrho_0}v \chi_R\|_{L^2}^2
		\right)
		+ \| B \chi_R \|_{L^2} \| v \chi'_R \|_{L^2}.
	\end{align}
	We then estimate the cutoff term. Since $\varrho_0 \not\equiv 0$, there exists $I \subset \mathbb{R}$ such that $\int_{I} \varrho_0 dy >0$, then by \eqref{eq:f-L2loc-estimate}, we have
	\begin{align*}
		\| v(t) \|_{H^1(I)} \leq C (\| \varrho_0 v \|_{L^2} + \| v_y \|_{L^2}) \leq C.
	\end{align*}
	Then we obtain
	\begin{align}\label{eq:uniqueness-v local bound}
		|v(y,t)|
		\leq |v(0,t)|
		+\left|\int_0^y v_y(z,t)\,dz\right|
		\leq C+
		|y|^{1/2}\|v_y(t)\|_{L^2}
		\leq C(1+|y|^{1/2}).
	\end{align}
	Applying the Gronwall inequality, with \eqref{eq:uniqueness-v local bound}, to \eqref{uniqueness energy inequality} and noticing that $B \in L^2( \mathbb{R} \times (0,T))$ and
	\begin{align*}
		\| v \chi'_R \|_{L^2}
		\leq
		\frac{C}{R} (\int_{A_R} |v|^2 dy)^{\frac{1}{2}}
		\leq
		\frac{C}{R} (\int_{A_R} (1+|y|^{\frac{1}{2}})^2 dy)^{\frac{1}{2}} \leq C,
	\end{align*}
	where $A_R = (-2R,-R) \cup (R,2R)$, then taking $R \to \infty$ and combining $v_{2y} \in L^2(0,T;L^{\infty}(\mathbb{R}))$ and the two solutions have the same initial data, we obtain
	\begin{align*}
		\| J \|_{L^2}+\| \sqrt{\varrho_0}v \|_{L^2} + \int_0^t \|v_y\|^2_{L^2} ds 
		= 0, \quad \text{for any}\   t\in (0,T),
	\end{align*}
	which implies that
	$$
	J\equiv0,
	\qquad
	\sqrt{\varrho_0}v\equiv0,
	\qquad
	v_y\equiv0.
	$$
	Thus, $v$ is independent of $y$. Since
	$\varrho_0\not\equiv0$, the equality
	$\sqrt{\varrho_0}v\equiv0$ further implies that $v\equiv0$.
	Consequently, we obtain
	$$
	(J_1,v_1)\equiv(J_2,v_2),
	$$
	which proves the uniqueness.
	
	Finally, the proof of \eqref{thm v regularity} can be proved similarly as in \cite{LiXin2020} and we omit the details here.
	\qed

	\section{Instantaneous loss of the \texorpdfstring{$L^2$}{L²}-integrability of the velocity}
	\label{sec:instantaneous-loss}
	
	The global strong solution constructed in the preceding sections belongs to
	a homogeneous Sobolev framework and does not require the
	velocity itself to belong to $L^2(\mathbb R)$. Under the additional
	slow-decay assumption \eqref{thm slow decay and v-0 L2},
	Theorem~\ref{thm1+} yields the propagation of the $L^2$-integrability of the velocity. In this section, we show that this
	integrability is lost instantaneously for a broad class of sufficiently
	rapidly decaying far-field density profiles.

	\subsection{A Hopf-type lemma}
	
	We first establish a Hopf-type lemma adapted to the transformed equation
	arising in our analysis, based on\cite{LiXin2024}.
	
	\begin{lemma}
		\label{lem:hopf-general-drift}
		Let $z_0,T>0$, and let
		$\Phi\in
		C_{\mathrm{loc}}^{2,1}
		\bigl((0,z_0)\times(0,T)\bigr)$
		satisfy
		\begin{align}\label{hopf interior positivity}
			\Phi(z,t)>0,
			\qquad
			(z,t)\in(0,z_0)\times(0,T),
		\end{align}
		and
		\begin{align}\label{hopf general equation}
			\mathscr L\Phi
			:=
			-\Phi_{zz}
			+a_0(z,t)\Phi_t
			+b(z,t)\Phi_z
			=
			F(z,t) \geq 0.
		\end{align}
		Assume that $a_0$, $b$, and $F$ are finite-valued functions in
		$(0,z_0)\times(0,T)$ and that $a_0 > 0$. Assume further that, for every
		$\tau\in(0,T)$, there exist positive constants
		$\delta_\tau$ and $C_\tau$ such that
		\begin{align}\label{hopf coefficient condition}
			b(z,t)\leq0,
			\qquad
			a_0(z,t)
			\leq
			C_\tau\bigl(-b(z,t)\bigr),
		\end{align}
		when $0<z<\delta_\tau$ and
		$|t-\tau|<\delta_\tau$. Then, for every $\tau\in(0,T)$,
		\begin{align}\label{hopf linear lower bound}
			\liminf_{z\to0^+}
			\frac{\Phi(z,\tau)}{z}>0.
		\end{align}
	\end{lemma}
	
	\begin{remark}
		The conclusion of Lemma~\ref{lem:hopf-general-drift} also remains valid
		under the more standard bounded-coefficient assumptions
		$|a_0(z,t)|+|b(z,t)|\leq C_\tau$
		near $(0,\tau)$, without any sign restriction on $b$.
		However, such boundedness assumptions are not suitable for our application to prove
		Theorem~\ref{thm3:instantaneous-loss}, since the coefficients in \eqref{hopf general equation} may be unbounded as $z\to0^+$.
	\end{remark}
	
	\begin{proof}
		Fix $\tau\in(0,T)$. Choose $r>0$ sufficiently small such that
		$2r<z_0$, $r<\tau$, $r<T-\tau$, and $r<\delta_\tau$.
		Set $P_*=(0,\tau)$ and
		$P_0^*=(r/2,\tau)$. Choose
		\begin{align*}
			0<\delta
			<
			\min\left\{
			\frac r4,
			\frac{r}{4C_\tau}
			\right\},
		\end{align*}
		and denote
		$D=
		B_{r/2}(P_0^*)\cap B_\delta(P_*)$.
		The ball $B_{r/2}(P_0^*)$ is tangent to the line $z=0$ at $P_*$,
		and $D\subset(0,z_0)\times(0,T)$.
		
		For $\zeta>0$, set
		\begin{align*}
			Q(z,t)
			=
			\left(z-\frac r2\right)^2+(t-\tau)^2
		\end{align*}
		and define
		\begin{align*}
			\psi(z,t)
			=
			e^{-\zeta Q(z,t)}
			-
			e^{-\zeta r^2/4}.
		\end{align*}
		A direct calculation gives
		\begin{align}\label{hopf barrier computation}
			\mathscr L\psi
			=
			2\zeta e^{-\zeta Q}
			\left[
			1
			-
			2\zeta
			\left(z-\frac r2\right)^2
			-
			\left\{
			(t-\tau)a_0
			+
			\left(z-\frac r2\right)b
			\right\}
			\right].
		\end{align}
		
		For any $(z,t) \in D$, one has $0<z<\delta<r/4$, and hence
		$z-r/2\leq-r/4$. By \eqref{hopf coefficient condition},
		\begin{align*}
			(t-\tau)a_0
			+
			\left(z-\frac r2\right)b
			\geq
			-\delta a_0
			+
			\frac r4(-b)
			\geq
			\left(
			\frac r4-C_\tau\delta
			\right)(-b)
			\geq0.
		\end{align*}
		Moreover,
		$\left(z-r/2\right)^2\geq r^2/16$ in $D$.
		Therefore, choosing $\zeta>8/r^2$, we obtain
		\begin{align}\label{hopf barrier strict subsolution}
			\mathscr L\psi<0
			\qquad
			\text{in }D.
		\end{align}
		
		Observe that $\partial D=\Gamma_1\cup\Gamma_2$, where
		\begin{align*}
			\Gamma_1
			&=
			\partial B_{\frac r2}(P_0^*)
			\cap
			\overline{B_\delta(P_*)},
			\\
			\Gamma_2
			&=
			\overline{B_{\frac r2}(P_0^*)}
			\cap
			\partial B_\delta(P_*).
		\end{align*}
		On $\Gamma_1$, one has $\psi=0$. Moreover, $\Gamma_2$ is a compact
		subset of $\{z>0,\ t>0\}$. Hence, by
		\eqref{hopf interior positivity} and the interior continuity of
		$\Phi$, $\min_{\Gamma_2}\Phi>0$.
		Since $\psi$ is bounded on $\Gamma_2$, we may choose
		$\varepsilon>0$ sufficiently small such that
		$\Phi-\varepsilon\psi\geq0$ on
		$\partial D\setminus\{P_*\}$.
		
		Since $\Phi>0$ in $D$ and $\psi(P)\to0$ as $P\to P_*$, we also have
		\begin{align}\label{hopf liminf boundary condition}
			\liminf_{\substack{P\to P_*\\P\in D}}
			\bigl(\Phi-\varepsilon\psi\bigr)(P)
			\geq0.
		\end{align}
		
		We claim that $\Phi-\varepsilon\psi\geq0$ in $D$. Set
		$w=\Phi-\varepsilon\psi$. Otherwise, there exists $P_1\in D$ such
		that $w(P_1)<0$. By \eqref{hopf liminf boundary condition}, there exists $\tilde{\delta}>0$,
		chosen sufficiently small so that
		$P_1\notin \overline{B_{\tilde{\delta}}(P_*)}$, such that
		\begin{align*}
			w>w(P_1)
			\qquad\text{in }D\cap B_{\tilde{\delta}}(P_*).
		\end{align*}
		Set
		\begin{align*}
			D_{\tilde{\delta}}
			=
			D\setminus \overline{B_{\frac{\tilde{\delta}}{2}}(P_*)}.
		\end{align*}
		On the newly created boundary
		$D\cap\partial B_{\frac{\tilde{\delta}}{2}}(P_*)$, we have
		$w>w(P_1)$, while on the remaining part of the original boundary,
		\begin{align*}
			w\geq0>w(P_1).
		\end{align*}
		Hence we have
		\begin{align*}
			w>w(P_1)
			\qquad\text{on }\partial D_{\tilde{\delta}}.
		\end{align*}
		Since $w$ is continuous on $\overline{D_{\tilde{\delta}}}$, it attains a strictly
		negative minimum there. This minimum cannot occur on the boundary, and
		therefore is attained at an interior point of $D_{\tilde{\delta}}$.
		
		At this interior minimum,
		$(w_t,w_z)=(0,0)$ and $w_{zz}\geq0$. Hence we have
		$\mathscr Lw\leq0$. On the other hand, by
		\eqref{hopf general equation} and
		\eqref{hopf barrier strict subsolution},
		\begin{align*}
			\mathscr Lw
			=
			F-\varepsilon\mathscr L\psi
			>0,
		\end{align*}
		which is a contradiction. Therefore,
		$\Phi\geq\varepsilon\psi$ in $D$.
		
		Setting $t=\tau$, we obtain
		\begin{align*}
			\Phi(z,\tau)
			\geq
			\varepsilon
			\left[
			e^{-\zeta(z-\frac r2)^2}
			-
			e^{-\frac{\zeta r^2}{4}}
			\right].
		\end{align*}
		As $z\to0^+$,
		\begin{align*}
			e^{-\zeta(z-\frac r2)^2}
			-
			e^{-\frac{\zeta r^2}{4}}
			=
			\zeta r e^{-\frac{\zeta r^2}{4}}z
			+
			o(z).
		\end{align*}
		Consequently,
		\begin{align*}
			\liminf_{z\to0^+}
			\frac{\Phi(z,\tau)}{z}
			\geq
			\varepsilon\zeta r
			e^{-\zeta r^2/4}
			>0.
		\end{align*}
		This completes the proof.
	\end{proof}

	\subsection{A tail averaging estimate}
	
	We next establish an $L^2$-estimate for the weighted tail averaging
	operator used in the final contradiction.
	
	\begin{lemma}
		\label{lem:tail-averaging-L2}
		Let $R_0>0$, and assume that
		$\varrho_0(y)>0$ for $y\geq R_0$.
		For $f\in L^2(R_0,\infty)$, define
		\begin{align*}
			(\mathcal Tf)(y)
			=
			\frac{1}{H(y)}
			\int_y^\infty
			\varrho_0(s)f(s) ds.
		\end{align*}
		Assume that
		\begin{align}\label{tail ratio upper condition}
			\mathfrak r_0(y)
			\leq
			C_0\lambda_0(y),
			\qquad
			y\geq R_0,
		\end{align}
		for some positive constant $C_0$, where $H$ and
		$(\lambda_0,\mathfrak r_0)$ are defined by
		\eqref{tail mass H definition} and
		\eqref{lambda and tail ratio definition}, respectively.
		Then
		\begin{align}\label{tail averaging L2 estimate}
			\|\mathcal Tf\|_{L^2(R_0,\infty)}
			\leq
			C_0^{1/2}
			\|f\|_{L^2(R_0,\infty)}.
		\end{align}
	\end{lemma}
	
	\begin{proof}
		For each fixed $y\geq R_0$, H\"older inequality gives
		\begin{align*}
			|\mathcal Tf(y)|^2
			\leq
			\frac{1}{H(y)}
			\int_y^\infty
			\varrho_0(s)|f(s)|^2 ds.
		\end{align*}
		Integrating with respect to $y$ and using Tonelli theorem, we obtain
		\begin{align*}
			\int_{R_0}^\infty
			|\mathcal Tf(y)|^2 dy
			\leq
			\int_{R_0}^\infty
			\varrho_0(s)|f(s)|^2
			\left(
			\int_{R_0}^s\frac{dy}{H(y)}
			\right)ds.
		\end{align*}
		
		Define
		$\mathcal A(s)
		=
		\varrho_0(s)
		\int_{R_0}^s H(y)^{-1} dy$.
		Then $\mathcal A(R_0)=0$ and
		\begin{align*}
			\mathcal A'(s)
			=
			-\lambda_0(s)\mathcal A(s)
			+
			\mathfrak r_0(s).
		\end{align*}
		Using \eqref{tail ratio upper condition}, we have
		\begin{align*}
			\mathcal A'(s)
			+
			\lambda_0(s)\mathcal A(s)
			\leq
			C_0\lambda_0(s).
		\end{align*}
		Let
		$\Lambda(s)=\int_{R_0}^s\lambda_0(\xi) d\xi$.
		Multiplying the above inequality by $e^{\Lambda(s)}$ and integrating
		over $(R_0,s)$ yields
		\begin{align*}
			0\leq
			\mathcal A(s)
			\leq
			C_0
			\left(
			1-e^{-\Lambda(s)}
			\right)
			\leq
			C_0.
		\end{align*}
		Consequently,
		\begin{align*}
			\int_{R_0}^\infty
			|\mathcal Tf(y)|^2 dy
			\leq
			C_0
			\int_{R_0}^\infty
			|f(s)|^2 ds,
		\end{align*}
		which proves \eqref{tail averaging L2 estimate}.
	\end{proof}

	\subsection{Proof of Theorem~\ref{thm3:instantaneous-loss}.}
	
	We divide the proof into four steps.
	
	\medskip
	\noindent
	\textbf{Step 1.}
	Define
	\begin{align}\label{time dependent tail momentum}
		\mathcal M(y,t)
		=
		\int_y^\infty
		\varrho_0(s)v(s,t)\,ds.
	\end{align}
	By H\"older inequality,
	\begin{align*}
		|\mathcal M(y,t)|
		\leq
		H(y)^{1/2}
		\|\sqrt{\varrho_0}\,v(t)\|_{L^2}.
	\end{align*}
	Therefore,
	\begin{align}\label{tail momentum uniform vanishing}
		\lim_{y\to+\infty}
		\sup_{0\leq t\leq T}
		|\mathcal M(y,t)|
		=0.
	\end{align}
	
	Recall that
	$G=\frac{\mu(\varrho)}{J}v_y
	-\frac{\varrho_0^\gamma}{J^\gamma}$ and
	$G_y=\varrho_0v_t$.
	The regularities of the strong solution imply
	$G\in L^{\infty}(0,T;H^1(\mathbb R))$. Hence, for a.e. $(y,t)\in (R_0,\infty) \times (0,T)$,
	it follows that
	\begin{align*}
		\mathcal M_t(y,t)
		=
		\int_y^\infty G_y(s,t)\,ds
		=
		-G(y,t),
	\end{align*}
	while
	$\mathcal M_y=-\varrho_0v$ and
	$(\frac{\mathcal M_y}{\varrho_0})_y=-v_y$.
	Thus,
	\begin{align}\label{intrinsic tail momentum equation}
		\mathcal M_t
		-
		\frac{\mu(\varrho)}{J}
		\left(
		\frac{\mathcal M_y}{\varrho_0}
		\right)_y
		=
		\pi>0,
		\qquad
		\pi
		=
		\frac{\varrho_0^\gamma}{J^\gamma}.
	\end{align}
	
	On every compact interval $K\subset \subset(R_0,\infty)$, the initial density
	has a positive lower bound. Hence the strong-solution regularities imply
	$
	v\in C([0,T];H^2(K)).
	$
	Together with the corresponding regularity of $J$, the representation
	$
	G
	=
	\frac{\mu(\varrho)}{J}v_y
	-
	\frac{\varrho_0^\gamma}{J^\gamma}
	$
	implies that $G\in C([0,T];H^1(K))$ .
	Using
	$\mathcal M_y=-\varrho_0v$,
	$\mathcal M_{yy}
	=-\varrho_{0y}v-\varrho_0v_y$,
	and
	$\mathcal M_t=-G$,
	we obtain
	\begin{align}\label{intrinsic M local regularity}
		\mathcal M
		\in
		C_{\mathrm{loc}}^{2,1}
		\bigl(
		(R_0,\infty)\times(0,T)
		\bigr).
	\end{align}
	
	\medskip
	\noindent
	\textbf{Step 2.}
	We first show that $\mathcal M(R,t)>0$ for some $R\geq R_0$ and all
	$0<t\leq T_*$.
	
	If $\mathcal M_0$ is not identically zero on $[R_0,\infty)$, then
	\eqref{initial right tail momentum sign} allows us to choose
	$R\geq R_0$ such that $\mathcal M_0(R)>0$. By the continuity of
	$\mathcal M(R,\cdot)$, there exists $T_*\in(0,T]$ such that
	$\mathcal M(R,t)>0$ for $0\leq t\leq T_*$.
	
	If $\mathcal M_0\equiv0$ on $[R_0,\infty)$, then
	$(\mathcal M_0)_y=-\varrho_0v_0=0$. By
	\eqref{eventual positivity rho0}, $v_0=0$ on $[R_0,\infty)$.
	Choosing any $R>R_0$, we have $v_{0y}(R)=0$, and therefore
	\begin{align*}
		\mathcal M_t(R,0)
		=
		-G_0(R)
		=
		\varrho_0(R)^\gamma
		>0.
	\end{align*}
	Since $\mathcal M_t(R,\cdot)=-G(R,\cdot)$ is continuous, there exists
	$T_*\in(0,T]$ such that
	$\mathcal M(R,t)>0$ for $0<t\leq T_*$.
	
	We next prove
	\begin{align}\label{strict positivity M general}
		\mathcal M(y,t)>0,
		\qquad
		y>R,
		\quad
		0<t<T_*.
	\end{align}
	Fix $Y>R$. Expanding \eqref{intrinsic tail momentum equation}, we obtain
	\begin{align}\label{expand intrinsic tail momentum equation}
		\mathcal M_t
		-
		\frac{\mu(\varrho)}
		{J\varrho_0}
		\mathcal M_{yy}
		+
		\frac{\mu(\varrho)\varrho_{0y}}
		{J\varrho_0^2}
		\mathcal M_y
		=
		\pi.
	\end{align}
	Since $\varrho_0$ is strictly positive on $[R,Y]$, this equation is
	uniformly parabolic on $[R,Y]\times[0,T_*]$.
	
	Set
	$\delta_Y
	=
	\max_{0\leq t\leq T_*}
	(-\mathcal M(Y,t))_+$.
	By \eqref{tail momentum uniform vanishing},
	$\delta_Y\to0$ as $Y\to+\infty$.
	The function $\mathcal M+\delta_Y$ is nonnegative on the parabolic
	boundary of $(R,Y)\times(0,T_*]$. Hence the weak maximum principle gives
	$\mathcal M+\delta_Y\geq0$. Letting $Y\to+\infty$, we obtain
	$\mathcal M(y,t)\geq0$ for $y>R$ and $0\leq t\leq T_*$.
	
	If $\mathcal M$ vanished at some
	$(y_*,t_*)\in(R,\infty)\times(0,T_*)$, then this point would be an
	interior minimum. Hence
	$\mathcal M_t=\mathcal M_y=0$ and
	$\mathcal M_{yy}\geq0$ at $(y_*,t_*)$.
	The left-hand side of
	\eqref{expand intrinsic tail momentum equation} would then be
	nonpositive, whereas $\pi(y_*,t_*)>0$, a contradiction.
	This proves \eqref{strict positivity M general}.

	\medskip
	\noindent
	\textbf{Step 3.}
	Define the normalized tail momentum
	\begin{align}\label{normalized tail momentum definition}
		\Phi(y,t)
		=
		\frac{\mathcal M(y,t)}{H(y)}.
	\end{align}
	Since $H_y=-\varrho_0$ and
	$\mathfrak r_0=\frac{\varrho_0}{H}$, a direct calculation from
	\eqref{intrinsic tail momentum equation} yields
	\begin{align}\label{normalized tail momentum equation}
		\Phi_t
		-
		\frac{\mu(\varrho)}
		{J\varrho_0}
		\left[
		\Phi_{yy}
		+
		(\lambda_0-2\mathfrak r_0)\Phi_y
		\right]
		=
		\frac{\pi}{H}.
	\end{align}
	Set
	$d_0=2\mathfrak r_0-\lambda_0$. By the lower inequality in
	\eqref{tail regularity comparison}, one has $d_0\geq0$, and hence
	\eqref{normalized tail momentum equation} becomes
	\begin{align*}
		\Phi_t
		-
		\frac{\mu(\varrho)}
		{J\varrho_0}
		\left(
		\Phi_{yy}-d_0\Phi_y
		\right)
		=
		\frac{\pi}{H}.
	\end{align*}
	
	We now introduce the compactifying coordinate adapted to \eqref{finite first moment condition}. Define
	\begin{align*}
		K(y)
		=
		\int_y^\infty H(s)\,ds.
	\end{align*}
	By Tonelli theorem,
	\begin{align*}
		K(y)
		=
		\int_y^\infty
		(s-y)\varrho_0(s)\,ds.
	\end{align*}
	Thus, \eqref{finite first moment condition} implies that
	$K(y)<\infty$ for $y\geq R$ and $K(y)\to0$ as $y\to\infty$.
	
	Define
	\begin{align}\label{finite moment compactification}
		z
		=
		\mathcal Z(y)
		:=
		K(y)+y^{-1/2},
		\qquad
		y\geq R.
	\end{align}
	Then
	\begin{align*}
		\mathfrak a(y)
		:=
		-\mathcal Z_y(y)
		=
		H(y)+\frac{1}{2y^{3/2}}>0,
	\end{align*}
	and
	\begin{align*}
		\mathfrak a_y(y)
		=
		-\varrho_0(y)
		-\frac{3}{4y^{5/2}}<0.
	\end{align*}
	Consequently, $\mathcal Z$ is strictly decreasing and
	$\mathcal Z(y)\to0$ as $y\to+\infty$. It therefore maps
	$[R,\infty)$ bijectively onto $(0,z_R]$, where
	$z_R=\mathcal Z(R)$. Let $y=Y(z)$ denote its inverse.
	
	Moreover, $\mathcal Z(y)\geq y^{-1/2}$, and hence
	\begin{align}\label{finite moment compactification not L2}
		\mathcal Z\notin L^2(R,\infty).
	\end{align}
	Set
	$
	W(z,t)
	=
	\Phi(Y(z),t).
	$
	Since $\mathcal Z_y=-\mathfrak a$, we have
	$\Phi_y=-\mathfrak a W_z$ and
	$\Phi_{yy}
	=
	\mathfrak a^2W_{zz}
	-
	\mathfrak a_yW_z.$
	Therefore, we obtain
	\begin{align*}
		\Phi_{yy}-d_0\Phi_y
		=
		\mathfrak a^2W_{zz}
		+
		(-\mathfrak a_y+d_0\mathfrak a)W_z.
	\end{align*}
	It follows from \eqref{normalized tail momentum equation} that
	\begin{align}\label{finite moment transformed equation}
		-W_{zz}
		+
		A(z,t)W_t
		+
		B(z,t)W_z
		=
		F(z,t)>0,
	\end{align}
	where, with $y=Y(z)$,
	\begin{align*}
		A(z,t)
		=
		\frac{J\varrho_0}
		{\mu(\varrho)\mathfrak a^2}, \quad
		B(z,t)
		=
		\frac{\mathfrak a_y-d_0\mathfrak a}
		{\mathfrak a^2},
		\quad
		F(z,t)
		=
		A(z,t)\frac{\pi}{H}.
	\end{align*}
	
	Since the assumptions of Theorem~\ref{thm3:instantaneous-loss} do not ensure the boundedness of $A$ near $z=0$, we exploit instead the structural relation between $A$ and $B$.
	Indeed, since $d_0\geq0$,
	\begin{align*}
		-B
		=
		\frac{-\mathfrak a_y+d_0\mathfrak a}
		{\mathfrak a^2}
		=
		\frac{
			\varrho_0
			+\dfrac{3}{4y^{5/2}}
			+d_0\mathfrak a
		}
		{\mathfrak a^2}
		\geq
		\frac{\varrho_0}{\mathfrak a^2}.
	\end{align*}
	In particular, $B\leq0$. Moreover, since
	$\mu(\varrho)\geq1$ and $J$ is uniformly bounded from above on
	$\mathbb R\times[0,T_*]$, there exists a constant $C_{T_*}>0$ such that
	\begin{align}\label{finite moment coefficient compensation}
		A(z,t)
		\leq
		C_{T_*}\bigl(-B(z,t)\bigr),
		\qquad
		0<z<z_R,
		\quad
		0<t<T_*.
	\end{align}
	
	By \eqref{strict positivity M general}, $W(z,t)>0$ for
	$0<z<z_R$ and $0<t<T_*$. Moreover,
	\eqref{intrinsic M local regularity} and the regularity of the coordinate
	transformation imply
	\begin{align*}
		W
		\in
		C_{\mathrm{loc}}^{2,1}
		\bigl((0,z_R)\times(0,T_*)\bigr).
	\end{align*}
	Therefore, Lemma~\ref{lem:hopf-general-drift}, together with
	\eqref{finite moment transformed equation} and
	\eqref{finite moment coefficient compensation}, yields, for every
	$\tau\in(0,T_*)$,
	\begin{align}\label{finite moment Hopf lower bound}
		\liminf_{z\to0^+}
		\frac{W(z,\tau)}{z}>0.
	\end{align}
	Equivalently, for every $\tau\in(0,T_*)$, there exist
	$c_\tau>0$ and $Y_\tau>R$ such that
	\begin{align}\label{finite moment tail average lower}
		\frac{\mathcal M(y,\tau)}{H(y)}
		\geq
		c_\tau\mathcal Z(y),
		\qquad
		y\geq Y_\tau.
	\end{align}

	\medskip
	\noindent
	\textbf{Step 4.}
	Fix any $\tau\in(0,T_*)$ and suppose, to the contrary, that
	$v(\cdot,\tau)\in L^2(\mathbb R)$.
	By the upper inequality in \eqref{tail regularity comparison},
	Lemma~\ref{lem:tail-averaging-L2}, with $R$ in place of $R_0$, gives
	\begin{align*}
		\frac{\mathcal M(\cdot,\tau)}{H(\cdot)}
		=
		\mathcal T(v(\tau))
		\in
		L^2(R,\infty).
	\end{align*}
	On the other hand, by
	\eqref{finite moment compactification} and
	\eqref{finite moment tail average lower}
	$\frac{\mathcal M(y,\tau)}{H(y)}
	\geq
	c_\tau\mathcal Z(y)
	\geq
	\frac{c_\tau}{\sqrt y}$
	for all sufficiently large $y$. Since
	$\int_1^\infty\frac{dy}{y}
	=
	\infty,$
	we conclude that
	$\frac{\mathcal M(\cdot,\tau)}{H(\cdot)}
	\notin
	L^2(R,\infty),$
	which is a contradiction.
	
	Therefore,
	$v(\cdot,\tau)\notin L^2(\mathbb R)$.
	Since $\tau\in(0,T_*)$ was arbitrary,
	\eqref{instantaneous velocity not L2} follows. Consequently,
	\eqref{velocity not spacetime L2} also holds.
	The proof of Theorem \ref{thm3:instantaneous-loss} is finished.
	\qed

	\section{Back to the Eulerian coordinates}
	
	In this section, we prove Corollary \ref{coro1}, which returns the results in Theorem \ref{thm1}, \ref{thm1+} and \ref{thm3:instantaneous-loss} to ones in the Eulerian coordinates. Let $(J,v)$ be
	the global strong solution obtained in Theorem~\ref{thm1}, and set
	$\varrho=\frac{\varrho_0}{J}$.
	
	For any $T>0$, the estimates established in the previous sections give
	\begin{align*}
		0<\underline{J}_T\leq J(y,t)\leq \overline{J}_T,
		\qquad (y,t)\in\mathbb R\times[0,T].
	\end{align*}
	Define the particle map
	$$\eta(y,t)=y+\int_0^t v(y,s) ds.$$
	
	By the local regularity of $v$, the above definition is well-defined for
	every $y\in\mathbb R$. Since $J_t=v_y$ and $J(y,0)=1$, we have
	\begin{align*}
		\eta_y(y,t)
		=1+\int_0^t v_y(y,s)\,ds
		=J(y,t).
	\end{align*}
	Consequently, for any $y_1<y_2$, we have
	\begin{align*}
		\underline{J}_T(y_2-y_1)
		\leq
		\eta(y_2,t)-\eta(y_1,t)
		\leq
		\overline{J}_T(y_2-y_1).
	\end{align*}
	In particular, it yields
	\begin{align*}
		\eta(y,t)\to+\infty
		\quad\text{as }y\to+\infty,
		\qquad
		\eta(y,t)\to-\infty
		\quad\text{as }y\to-\infty.
	\end{align*}
	Hence, for each $t\in[0,T]$, $\eta(\cdot,t)$ and its inverse are Lipschitz
	maps from $\mathbb R$ into itself, respectively.
	
	We now define the Eulerian density and velocity by
	\begin{align*}
		\rho(x,t)
		=\varrho(\eta^{-1}(x,t),t)=\frac{\varrho_0(\eta^{-1}(x,t),t)}{J(\eta^{-1}(x,t),t)},
		\qquad
		u(x,t)
		=v(\eta^{-1}(x,t),t).
	\end{align*}
	For a function $f$ and its Lagrangian counterpart $\tilde{f} = f \circ \eta$, where $f \circ \eta$ represents the composite function.
	
	Direct calculations gives
	$$
	\rho_t+(\rho u)_x=0,
	$$
	and
	$$
	\rho(u_t+uu_x)
	+(\rho^\gamma)_x
	=
	\bigl(\mu(\rho)u_x\bigr)_x.
	$$
	Thus $(\rho,u)$ satisfies \eqref{eq1}.
	
	We next verify the regularity of the solutions. Let
	$Y(\cdot,t)=\eta(\cdot,t)^{-1}$. Since $J$ has uniform positive lower and upper bounds, the spatial
	regularities can be transferred between the two coordinate systems. In particular,
	\begin{align*}
		u_x\circ\eta
		=
		\frac{v_y}{J},
		\qquad
		u_{xx}\circ\eta
		=
		\frac{v_{yy}}{J^2}
		-
		\frac{v_yJ_y}{J^3}.
	\end{align*}
	Since $\frac{v_y}{J} \in C([0,T];H^1(\mathbb R)) \cap L^2(0,T;H^2(\mathbb R))$,
	it follows that
	\begin{align*}
		u_x\in C([0,T];H^1(\mathbb R))
		\cap L^2(0,T;H^2(\mathbb R)).
	\end{align*}
	
	Moreover, it is direct to verify
	\begin{align*}
		\int_{\mathbb R}\rho u^2 dx
		=
		\int_{\mathbb R}\varrho_0v^2 dy,
	\end{align*}
	and
	\begin{align*}
		\sqrt{\rho} u
		=
		\left(
		\frac{\sqrt{\varrho_0}\,v}{\sqrt J}
		\right)\circ Y.
	\end{align*}
	Thus it yields
	\begin{align*}
		\sqrt{\rho}\,u
		\in C([0,T];L^2(\mathbb R)).
	\end{align*}
	Furthermore, it follows from $\dot u\circ\eta=v_t$, $\dot u:=u_t+uu_x$ that
	$$\int_{\mathbb R}\rho|\dot u|^2 dx = \int_{\mathbb R}\varrho_0|v_t|^2 dy,$$
	which yields
	\begin{align*}
		\sqrt{\rho}\,\dot u
		\in L^\infty(0,T;L^2(\mathbb R)).
	\end{align*}
	
	Similarly, using
	\begin{align*}
		\rho\circ\eta
		=
		\frac{\varrho_0}{J},
		\qquad
		\rho^\beta\circ\eta=\varrho^\beta,
		\qquad
		\rho^\gamma\circ\eta=\varrho^\gamma.
	\end{align*}
	we obtain
	\begin{align*}
		\rho\in C([0,T];L^1(\mathbb R)\cap H^2(\mathbb R)),
		\qquad
		\rho^\beta,\rho^\gamma
		\in C([0,T];H^2(\mathbb R)).
	\end{align*}
	
	Next, we verify the regularity of $\rho$ to $t$. A direct
	calculation gives
	\begin{align*}
		\rho_t\circ\eta
		=
		-\frac{\varrho_0v_y}{J^2}
		-\frac{\varrho_{0y}v}{J^2}
		+\frac{\varrho_0vJ_y}{J^3}.
	\end{align*}
	Using \eqref{decay condition},
	together with the regularities of
	$\sqrt{\varrho_0}v$, $v_y$, and $J$, we obtain
	\begin{align*}
		\rho_t\in C([0,T];L^2(\mathbb R)).
	\end{align*}
	
	Finally, since $\varrho_0\in H^2(\mathbb R)$, we obtain
	$\lim_{|y|\to\infty}\varrho_0(y)=0$.
	Since $\varrho(y,t)=\frac{\varrho_0(y)}{J(y,t)}$
	and $J$ has a uniform positive lower bound on every finite time
	interval, it follows that
	\begin{align*}
		\lim_{|y|\to\infty}\varrho(y,t)=0.
	\end{align*}
	As $\eta(y,t)\to\pm\infty$ as $y\to\pm\infty$, we conclude that
	\begin{align*}
		\lim_{|x|\to\infty}\rho(x,t)=0,
		\qquad t\geq0.
	\end{align*}
	
	Then we prove the uniqueness of the solution in the Eulerian coordinate. Let
	$(\widetilde{\rho},\widetilde{u})$ be another strong solution with
	the same initial data. We first show that the particle flow associated
	with $\widetilde{u}$ is globally well defined. By the regularity of
	$\widetilde{u}$,
	$$
	\widetilde{u}\in L^1(0,T;H^1_{\rm loc}(\mathbb R)),
	\qquad
	\widetilde{u}_x\in L^1(0,T;L^\infty(\mathbb R)).
	$$
	Hence, setting
	$$
	L(t)=\|\widetilde{u}_x(t)\|_{L^\infty},
	\qquad
	b(t)=|\widetilde{u}(0,t)|,
	$$
	we have $L,b\in L^1(0,T)$ and
	$$
	|\widetilde{u}(x,t)|
	\leq b(t)+L(t)|x|.
	$$
	Therefore, there exists a unique local solution to
	$$
	\widetilde{\eta}_t(y,t)
	=\widetilde{u}(\widetilde{\eta}(y,t),t),
	\qquad
	\widetilde{\eta}(y,0)=y.
	$$
	Moreover,
	$$
	|\widetilde{\eta}(y,t)|
	\leq
	\left(
	|y|+\int_0^t b(s)\,ds
	\right)
	\exp\left\{\int_0^tL(s)\,ds\right\}.
	$$
	Thus the particle trajectory cannot escape to infinity in finite
	time, and $\widetilde{\eta}(y,\cdot)$ is defined on the whole
	interval $[0,T]$ for every $y\in\mathbb R$.
	
	Furthermore, for $y_1<y_2$, the Lipschitz continuity of
	$\widetilde{u}$ in the spatial variable gives
	$$
	e^{-\int_0^tL(s) ds}(y_2-y_1)
	\leq
	\widetilde{\eta}(y_2,t)-\widetilde{\eta}(y_1,t)
	\leq
	e^{\int_0^tL(s) ds}(y_2-y_1).
	$$
	Consequently, $\widetilde{\eta}(\cdot,t)$ and its inverse are Lipschitz
	maps from $\mathbb R$ into itself for every $t\in[0,T]$.
	
	Set
	$$
	\widetilde{v}(y,t)
	=
	\widetilde{u}(\widetilde{\eta}(y,t),t),
	\qquad
	\widetilde{J}(y,t)
	=
	\widetilde{\eta}_y(y,t).
	$$
	The continuity equation yields
	$$
	\widetilde{J}(y,t)
	\widetilde{\rho}(\widetilde{\eta}(y,t),t)
	=
	\varrho_0(y),
	$$
	and a direct change of variables shows that
	$(\widetilde{J},\widetilde{v})$ satisfies the Lagrangian system with
	the same initial data as $(J,v)$. Hence, by the uniqueness of the
	Lagrangian strong solution, we obtain
	$$
	(\widetilde{J},\widetilde{v})=(J,v).
	$$
	Since
	$$
	\widetilde{\eta}(y,t)
	=
	y+\int_0^t\widetilde{v}(y,s) ds,
	\qquad
	\eta(y,t)
	=
	y+\int_0^tv(y,s) ds,
	$$
	we obtain $\widetilde{\eta}=\eta$, and therefore
	$$
	(\widetilde{\rho},\widetilde{u})=(\rho,u),
	$$
	which proves (i) in Corollary \ref{coro1}.
	
	Next, we prove (ii) in Corollary \ref{coro1}. Under the assumptions in (ii), 
	the Lagrangian velocity $v$ satisfies
	\begin{align*}
		v(y,t) \in L^2(0,T;L^2(\mathbb{R})).
	\end{align*} 
	Since the Eulerian solution $(\rho,u)$ constructed from the Lagrangian solution $(J,v)$ and $J$ has positive upper bound, we have, for any $T>0$,
	\begin{align*}
		\int_0^T \int_{\mathbb{R}} |u(x,t)|^2 dx dt 
		=
		\int_0^T \int_{\mathbb{R}} |v(y,t)|^2 J(y,t) dy dt
		\leq
		C \int_0^T \int_{\mathbb{R}} |v(y,t)|^2 dy dt,
	\end{align*}
	which proves (ii).
	
	Finally, we prove (iii) in Corollary \ref{coro1}. By Theorem \ref{thm3:instantaneous-loss}, we obtain that the Lagrangian velocity $v$ satisfies
	\begin{align*}
		v(\cdot,t) \notin L^2(\mathbb{R}), \qquad \text{for any}\  0<t<T_*.
	\end{align*} 
	Since the Eulerian solution $(\rho,u)$ constructed from the Lagrangian solution $(J,v)$ and $J$ has positive lower bound, we have
	\begin{align*}
		\int_{\mathbb{R}} |u(x,t)|^2 dx 
		=
		\int_{\mathbb{R}} |v(y,t)|^2 J(y,t) dy
		\geq
		c \int_{\mathbb{R}} |v(y,t)|^2 dy,
	\end{align*}
	for any $t\in (0,T_*)$.
	Then we conclude that
	\begin{align*}
		u(\cdot,t) \notin L^2(\mathbb{R}),\qquad \text{for any}\  0<t<T_*.
	\end{align*}
	The proof of Corollary \ref{coro1} is finished.
	\qed
	
	\section*{Acknowledgment}
	Q. Jiu was partially supported by the National Natural Science Foundation of China (No. 12671278).
	
	\section*{Data Availability Statement}
	
	This study does not involve the generation or
	analysis of datasets, as it is purely theoretical
	and based on mathematical analysis.
	
	\section*{Declarations}
	
	\noindent\textbf{Conflict of interest.}
	The authors declare that they have no conflict of interest.
	
	\medskip
	\noindent\textbf{AI usage.}
	The main mathematical ideas and results of this paper were developed by the authors. ChatGPT (including GPT-5.6 and GPT-6) was used as an auxiliary tool to discuss certain technical arguments, examine intermediate calculations and assumptions, explore illustrative examples, and assist with the organization and presentation of parts of the proofs. All mathematical results, proofs, and examples were independently verified by the authors, who take full responsibility for the content of this paper.

\end{document}